\documentclass[11pt]{article}
\pdfoutput=1
\usepackage[margin=1.05in]{geometry}
\usepackage{amsmath,amssymb,amsthm}
\usepackage{tikz}
\usetikzlibrary{calc}
\usepackage{booktabs,array}
\usepackage{enumitem}
\usepackage[section]{placeins}
\usepackage{float}
\usepackage[colorlinks=true,linkcolor=blue!45!black,citecolor=blue!45!black,urlcolor=blue!45!black]{hyperref}

\theoremstyle{definition}
\newtheorem{theorem}{Theorem}[section]
\newtheorem{lemma}[theorem]{Lemma}
\newtheorem{proposition}[theorem]{Proposition}
\newtheorem{observation}[theorem]{Observation}

\DeclareMathOperator{\first}{first}
\DeclareMathOperator{\last}{last}
\DeclareMathOperator{\dist}{dist}
\newcommand{\rv}{^{R}}
\newcommand{\bb}[2]{\mathrm{bb}(#1,#2)}
\newcommand{\case}[1]{\par\medskip\noindent\textit{CASE #1.}\enspace}
\newcommand{\para}[1]{\par\medskip\noindent\textit{#1}\enspace}

\tikzset{
  hp/.style={line width=1.1pt, cyan!75!blue},
  removed/.style={line width=0.9pt, orange!95!black, densely dashed},
  other/.style={line width=0.6pt, gray!70},
  pairf/.style={line width=1.1pt, cyan!75!blue, dotted},
  vtx/.style={circle, fill=black, inner sep=1.2pt},
  endp/.style={circle, draw=black, fill=white, line width=0.6pt, inner sep=1.4pt},
  lab/.style={font=\footnotesize},
  box/.style={draw, rounded corners=2pt, font=\footnotesize, inner sep=3pt, align=center, fill=white},
  dep/.style={-latex, line width=0.5pt, black}
}
\newcommand{\seg}[4]{\draw[hp] (#1,#3) -- (#2,#3); \node[lab,fill=white,inner sep=1.5pt] at ($(#1,#3)!0.5!(#2,#3)$) {#4};}

\title{Backbite reconfiguration of Hamiltonian paths\\ under Ore's condition}
\author{Albi Kazazi\\[2pt] {\normalsize Department of Mathematics and Statistics, York University, Toronto, Canada}\\ {\normalsize\texttt{ak87@yorku.ca}}}
\date{3 December 2026}

\begin{document}
\maketitle

\begin{abstract}
A backbite on a Hamiltonian path adds an edge at an endpoint and deletes an edge of the path so that the result is again a Hamiltonian path. Let $R(G)$ be the graph on the Hamiltonian paths of a graph $G$ in which two paths are adjacent when one backbite takes one to the other. We prove that if $G$ has $n$ vertices and satisfies Ore's condition, then $R(G)$ is connected and has diameter at most $174n+6$. This proves the author's conjecture that $R(G)$ is connected at minimum degree at least $n/2$. The connectivity was first proved by Estereg, with a computer-assisted proof that gives no polynomial bound on the diameter. Our proof needs no computer. We also prove that any two Hamiltonian cycles of $G$ are joined by at most $174m$ switches, each replacing at most $4$ edges of the cycle, where $m$ is the number of edges of one cycle that are not edges of the other. Kleer, Patel and Stroh proved such a bound with $10$ in place of $4$ for minimum degree at least $n/2+7$ and asked for the smallest such number. Their counterexamples exclude $2$, so the answer is $3$ or $4$.
\end{abstract}

\section{Introduction}\label{sec:intro}

Let $G$ be a graph on $n$ vertices. A backbite on a Hamiltonian path of $G$ adds an edge of $G$ from an endpoint of the path to another vertex of the path, and deletes an edge of the path so that the result is again a Hamiltonian path. The reconfiguration graph $R(G)$ has the Hamiltonian paths of $G$ as its vertices. Two Hamiltonian paths are adjacent in $R(G)$ when a single backbite carries one to the other. A Hamiltonian path and its reversal are the same vertex of $R(G)$. The distance between two Hamiltonian paths in $R(G)$ is the least number of backbites that carries one to the other.

Following Ore \cite{O}, we say that $G$ is an \emph{Ore graph} if $\deg(x)+\deg(y)\ge n$ for every two distinct nonadjacent vertices $x$ and $y$ of $G$.

\begin{theorem}\label{thm:main}
Let $G$ be an Ore graph on $n\ge 3$ vertices. Then $R(G)$ is connected, and the diameter of $R(G)$ is at most $174n+6$.
\end{theorem}

By Ore's theorem \cite{O}, an Ore graph on at least three vertices has a Hamiltonian cycle, so $R(G)$ is not empty. Every graph on $n$ vertices with minimum degree at least $n/2$ is an Ore graph. Thus Theorem \ref{thm:main} implies Conjecture 7.8 of \cite{K}, which states that minimum degree at least $n/2$ suffices for $R(G)$ to be connected. Ore's condition also allows vertices of small degree. For $n\ge 5$, the graph obtained from the complete graph on $n-1$ vertices by adding a vertex joined to two of its vertices is an Ore graph with minimum degree $2$.

The connectivity of $R(G)$ for Ore graphs was first proved by Estereg \cite{E}. That proof is computer-assisted, with a computer search that settles several thousand cases. Its induction multiplies the number of backbites by a constant for each pair of nonadjacent vertices of $G$, so it gives no polynomial bound on the diameter of $R(G)$. \c{C}am \cite{C} extended the computer-assisted proof to the graphs in which $\deg(x)+\deg(y)\ge n-1$ for every two distinct nonadjacent vertices $x$ and $y$. Our proof of Theorem \ref{thm:main} is different. Estereg \cite{E} asks for a proof that needs no computer, and asks whether the diameter of $R(G)$ is polynomial in $n$. Our proof needs no computer, and Theorem \ref{thm:main} shows that the diameter is at most linear in $n$. For graphs with minimum degree at least $(2n-1)/3$ the bound $O(n^2)$ was known \cite{K}, and Theorem \ref{thm:main} improves it to a linear one.

The order of this bound cannot be improved. A backbite removes one edge of the path, and for $n\ge 4$ the complete graph on $n$ vertices has two Hamiltonian paths with no common edge. So the diameter of its reconfiguration graph is at least $n-1$. We do not know the smallest constant that can replace $174$.

Our second result concerns the Hamiltonian cycles of $G$. Let $H$ and $H'$ be Hamiltonian cycles of $G$ and let $k$ be a positive integer. Following Kleer, Patel and Stroh \cite{KPS}, we say that $H'$ is obtained from $H$ by a \emph{switch of size $k$} if exactly $k$ edges of $H'$ are not edges of $H$.

\begin{theorem}\label{thm:switch}
Let $G$ be an Ore graph on $n\ge 3$ vertices. Let $C$ and $D$ be Hamiltonian cycles of $G$, and let $m$ be the number of edges of $D$ that are not edges of $C$. Then the following hold.
\begin{enumerate}[label=(\roman*),nosep]
\item There are Hamiltonian cycles $C=Z_0,Z_1,\dots,Z_q=D$ of $G$ with $q\le m$ such that $Z_{i+1}$ is obtained from $Z_i$ by a switch of size at most $10$ for $0\le i\le q-1$.
\item There are Hamiltonian cycles $C=Z_0,Z_1,\dots,Z_q=D$ of $G$ with $q\le 174m$ such that $Z_{i+1}$ is obtained from $Z_i$ by a switch of size at most $4$ for $0\le i\le q-1$.
\end{enumerate}
\end{theorem}

In the terms of \cite{KPS}, Theorem \ref{thm:switch} says that the class of Ore graphs is strongly $4$-switch irreducible for Hamiltonian cycles. Kleer, Patel and Stroh proved that the class of graphs with minimum degree at least $n/2+7$ is strongly $10$-switch irreducible. They asked for the smallest $k$ such that the graphs with minimum degree at least $n/2+c$ are strongly $k$-switch irreducible, where $c$ is a small constant. They also gave graphs with minimum degree at least $2n/3-1$ in which switches of size at most $2$ do not suffice. Theorem \ref{thm:switch} shows that $k=4$ suffices with $c=0$. So the smallest $k$ is $3$ or $4$ for every constant $c\ge 0$. Theorem \ref{thm:switch} also replaces the bound on the minimum degree by Ore's condition. \c{C}am \cite{C} showed that the theorem of \cite{E} implies that any two Hamiltonian cycles of an Ore graph are joined by a sequence of switches of size at most $4$. Theorem \ref{thm:switch}(ii) adds the bound $174m$ on the number of switches, which strong irreducibility requires, and its proof needs no computer.

\para{The proof.} We call a path closable if its endpoints are adjacent. A closable Hamiltonian path is a Hamiltonian cycle with one edge removed. Let $P$ and $Q$ be Hamiltonian paths of $G$. Each of them is closable or becomes closable after one backbite. Let $C$ and $D$ be the Hamiltonian cycles of these two closable paths. The proof has at most $n$ stages. A stage starts at a closable path of the current cycle and ends at a closable path of a Hamiltonian cycle of $G$ that has more edges in common with $D$. It costs at most $174$ backbites. A stage has two parts. The first part involves no backbite. It finds a pair $f$ of vertices and a 2-factor $T$ of the graph $G+f$, which is $G$ with $f$ added as an edge. The 2-factor $T$ differs from the current cycle in at most four edges and has at least two more edges of $D$. The second part reaches, by backbites, a closable path of a Hamiltonian cycle that is close to $T$. Its main tool is Lemma \ref{lem:excess}. It says that a Hamiltonian path with at most four edges outside a Hamiltonian cycle $C$ is within $140$ backbites of every closable path of $C$.

The first part of a stage follows the scheme of the proof of Theorem 1 in \cite{KPS}. That proof increases the number of common edges with a target cycle by a switch along a short alternating trail, and then it reconnects the resulting 2-factor. Kleer, Patel and Stroh use minimum degree at least $n/2+7$ to find the two edges that close the switch away from the trail. In our proof the pair $f$ takes the place of these two edges, and Ore's condition is enough to replace it by edges of $G$ afterwards. The second part of a stage is new. It shows that the passage from one Hamiltonian cycle to the next costs a bounded number of backbites.

\begin{figure}[ht]
\centering
\begin{tikzpicture}[x=0.97cm,y=1cm]
\node[box] (T) at (-1.0,0) {Theorem \ref{thm:main}};
\node[box] (L41) at (-7.0,-1.5) {Lemma \ref{lem:single}\\ trails};
\node[box] (P32) at (-4.1,-1.5) {Proposition \ref{prop:select}\\ choice of the 2-factor};
\node[box] (P33) at (1.1,-1.5) {Proposition \ref{prop:stage}\\ one stage};
\node[box] (L44) at (-6.7,-3.2) {Lemma \ref{lem:join}\\ joining two cycles};
\node[box] (L51) at (-3.9,-3.2) {Lemma \ref{lem:excess}\\ paths close to $C$};
\node[box] (SC) at (-1.4,-3.2) {Lemma \ref{lem:samecycle}\\ one cycle};
\node[box] (L52) at (1.4,-3.2) {Lemma \ref{lem:merger}\\ merger};
\node[box] (L53) at (4.3,-3.2) {Lemma \ref{lem:completion}\\ completion};
\node[box] (L42) at (7.0,-3.2) {Lemmas \ref{lem:repair}, \ref{lem:reconnect}\\ 2-factors};
\node[box] (L81) at (-7.1,-4.9) {Lemma \ref{lem:pathrepair}\\ path repair};
\node[box] (L82) at (-4.6,-4.9) {Lemma \ref{lem:reduce}\\ one reduction};
\node[box] (RO) at (-1.4,-4.9) {Lemma \ref{lem:rotate}\\ rotating};
\node[box] (L62) at (2.6,-4.9) {Lemma \ref{lem:cyclic}\\ paths that follow cycles};
\node[box] (L31) at (-0.1,-6.8) {Lemma \ref{lem:closing}\\ closing a path};
\node[box] (L23) at (2.95,-6.8) {Observation \ref{lem:crossing}\\ counting};
\node[box] (FL) at (6.1,-6.8) {Lemma \ref{lem:flip}\\ changing direction};
\draw[dep] (P32) to[bend left=8] (T);
\draw[dep] (P33) -- (T);
\draw[dep] (L41) -- (P32);
\draw[dep] (L51) to[bend left=10] (P33);
\draw[dep] (L52) -- (P33);
\draw[dep] (L53) to[bend right=6] (P33);
\draw[dep] (L42.north west) to[bend right=10] (P33.east);
\draw[dep] (L42) -- (L53);
\draw[dep] (L52) -- (L53);
\draw[dep] (L44.north east) to[bend left=8] (P33.west);
\draw[dep] (L44.south) to[bend right=10] (L82.north west);
\draw[dep] (L81) -- (L82);
\draw[dep] (L82) -- (L51);
\draw[dep] (L62) -- (L52);
\draw[dep] (L62.north east) to[bend left=6] (L53.south);
\draw[dep] (L62.south west) .. controls (-0.6,-6.05) and (-2.6,-6.05) .. (L82.south east);
\draw[dep] (SC) -- (T);
\draw[dep] (SC) -- (L51);
\draw[dep] (SC.south west) -- (L82.north east);
\draw[dep] (RO) -- (SC);
\draw[dep] (SC.south east) -- (L62.north west);
\draw[dep] (RO) -- (L62);
\draw[dep] (L31.north west) to[bend left=12] (L82.south);
\draw[dep] ($(L31.north)+(-0.18,0)$) -- ($(T.south east)+(-0.28,0)$);
\draw[dep] ($(L31.north)+(0.2,0)$) -- ($(P33.south west)+(0.05,0)$);
\draw[dep] (L23) -- (L31);
\draw[dep] (L23.north) -- ($(L62.south)+(0.2,0)$);
\draw[dep] (FL.north west) -- ($(L62.south)+(1.15,0)$);
\end{tikzpicture}
\caption{The dependencies in the proof of Theorem \ref{thm:main}. An arrow from one box to another means that the first is used in the proof of the second.}\label{fig:deps}
\end{figure}
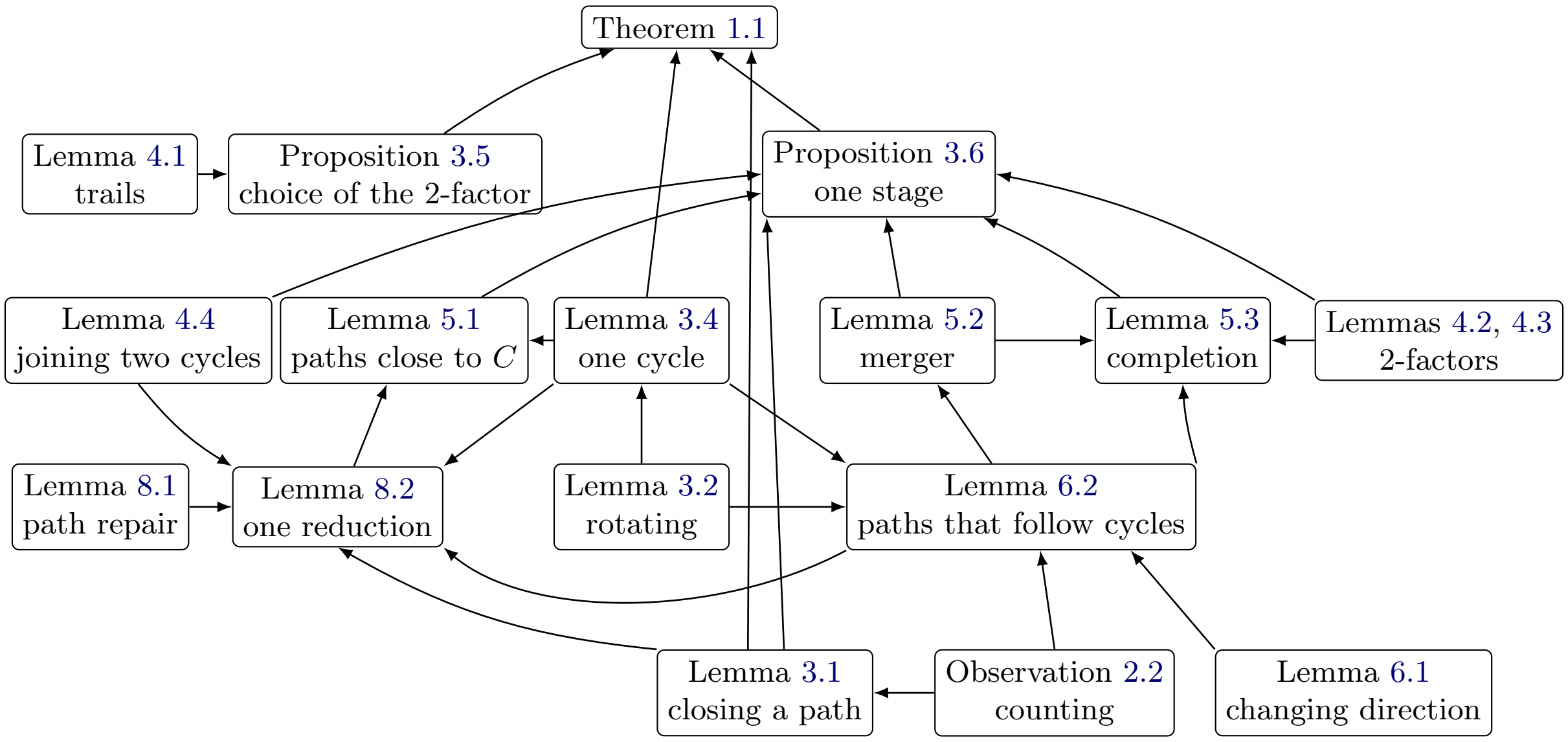

\para{Organization.} Section \ref{sec:defs} has the definitions. Section \ref{sec:proof} proves Theorem \ref{thm:main} from Proposition \ref{prop:select}, which chooses the 2-factor, and Proposition \ref{prop:stage}, which is one stage. Section \ref{sec:factors} contains the statements about 2-factors, among them the proof of Proposition \ref{prop:select}. Section \ref{sec:stage} proves Proposition \ref{prop:stage} from three lemmas on backbites, and Sections \ref{sec:cyclic} to \ref{sec:excess} prove these lemmas. Section \ref{sec:switch} proves Theorem \ref{thm:switch}. Figure \ref{fig:deps} shows which statement is used where. Table \ref{tab:costs} at the end of Section \ref{sec:excess} lists the number of backbites that each statement allows.

\section{Definitions}\label{sec:defs}

All graphs are finite and simple. Throughout the paper $G$ is a graph on $n$ vertices. For vertices $x$ and $y$ of $G$ we write $x\sim y$ when $xy\in E(G)$, and we write $\deg(x)$ for the degree of $x$ in $G$. For a set $U$ of vertices of $G$ we write $G[U]$ for the subgraph of $G$ induced by $U$.

\para{Sequences.} Let $S=(x_1,\dots,x_r)$ be a sequence of distinct vertices of $G$. We write $\first(S)=x_1$ and $\last(S)=x_r$, and we write $|S|=r$. We write $S\rv$ for the sequence $(x_r,\dots,x_1)$, and $V(S)$ for the set of vertices of $S$. For two sequences $S$ and $S'$ on disjoint sets of vertices, $SS'$ is the sequence $S$ followed by $S'$. We say that $S$ is a \emph{path} of $G$ if $x_i\sim x_{i+1}$ for $1\le i\le r-1$. We write $E(S)$ for the set of these $r-1$ edges, and we call $x_1$ and $x_r$ the endpoints of $S$.

\para{Hamiltonian paths.} A Hamiltonian path of $G$ is a path of $G$ that contains all the vertices of $G$. The sequences $H$ and $H\rv$ are the same Hamiltonian path.

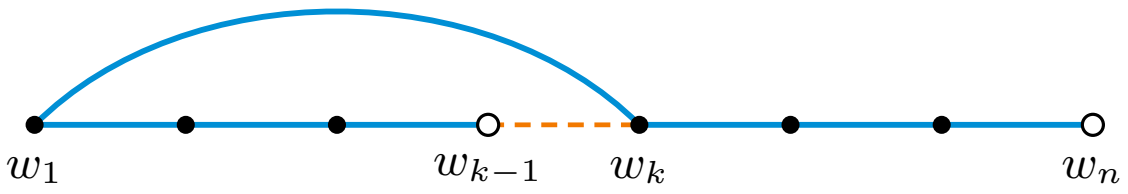
\begin{figure}[ht]
\centering
\begin{tikzpicture}[x=1cm,y=1cm]
\foreach \a/\b in {0/1,1/2,2/3,4/5,5/6,6/7} \draw[hp] (\a,0) -- (\b,0);
\draw[removed] (3,0) -- (4,0);
\draw[hp] (0,0) .. controls (1,1.0) and (3,1.0) .. (4,0);
\foreach \x in {0,1,2,4,5,6} \node[vtx] at (\x,0) {};
\node[endp] at (3,0) {}; \node[endp] at (7,0) {};
\node[lab] at (0,-0.3) {$w_1$}; \node[lab] at (3,-0.3) {$w_{k-1}$}; \node[lab] at (4,-0.3) {$w_k$}; \node[lab] at (7,-0.3) {$w_n$};
\end{tikzpicture}
\caption{The backbite $\bb{w_1}{w_k}$. The edge $w_{k-1}w_k$ is removed and the edge $w_1w_k$ is added. The new endpoints are $w_{k-1}$ and $w_n$.}\label{fig:backbite}
\end{figure}

\para{Backbites.} Let $H$ be a Hamiltonian path of $G$, let $u$ be an endpoint of $H$, and let $v$ be a neighbour of $u$ in $G$ that is not next to $u$ in $H$. As in \cite{K}, we write $\bb{u}{v}$ for the backbite of $H$ applied at the endpoint $u$ whose added edge is $uv$. The following observation gives its result. See Figure \ref{fig:backbite}.

\begin{observation}\label{obs:backbite}
Let $H=(w_1,\dots,w_n)$ be a Hamiltonian path of $G$ and let $3\le k\le n$ with $w_1\sim w_k$. Then $\bb{w_1}{w_k}$ results in the Hamiltonian path
\[
(w_{k-1},w_{k-2},\dots,w_1,w_k,w_{k+1},\dots,w_n).
\]
It removes the edge $w_{k-1}w_k$, and the new endpoint is $w_{k-1}$.
\end{observation}

So $\bb{w_1}{w_k}$ reverses the part of $H$ before $w_k$ and does not change the part from $w_k$ on. In particular a backbite at one endpoint never moves the other endpoint. A backbite at $w_n$ is a backbite at the first vertex of $H\rv$. The order of the two arguments matters when both are endpoints, since $\bb{w_1}{w_n}$ removes $w_{n-1}w_n$ and $\bb{w_n}{w_1}$ removes $w_1w_2$. A backbite is invertible, since after $\bb{w_1}{w_k}$ the backbite $\bb{w_{k-1}}{w_k}$ recovers $H$. So adjacency in $R(G)$ is symmetric.

We often apply a backbite to the first part of a path. Let $XY$ be a Hamiltonian path of $G$, and consider a backbite at $\first(X)$ whose added edge goes to a vertex of $X$. It reverses a part of $X$ and does not change $Y$. So it takes $XY$ to $X'Y$, where $X'$ is the result of the same backbite on the path $X$.

For Hamiltonian paths $P$ and $Q$ of $G$ we write $\dist(P,Q)$ for the distance between $P$ and $Q$ in $R(G)$. Thus $\dist(P,Q)\le k$ means that at most $k$ backbites carry $P$ to $Q$. When the backbites are in a graph $F$ other than $G$ we write $\dist_F(P,Q)$.

\para{Closable paths.} We say that a path of $G$ is \emph{closable} if it has at least three vertices and its endpoints are adjacent. The edge between its endpoints is its \emph{closing edge}. A closable path and its closing edge form a cycle of $G$. Conversely, let $K$ be a cycle of $G$ and let $e$ be an edge of $K$. We write $K-e$ for the path formed by the other edges of $K$. It is a closable path with the closing edge $e$. As a sequence, $K-e$ can be read from either endpoint, and we say from which one when it matters. We say that a sequence $X$ is a \emph{closable path of $K$} if $X$ is $K-e$ for an edge $e$ of $K$. So the reversal of a closable path of $K$ is a closable path of $K$, and a closable Hamiltonian path of $G$ is a closable path of a Hamiltonian cycle of $G$. For each vertex $x$ of $K$ there are two closable paths of $K$ with first vertex $x$. If one of them is $(x,x_2,\dots,x_r)$, then the other is $(x,x_r,\dots,x_2)$.

Let $U$ and $W$ be vertex-disjoint cycles of $G$ with $V(U)\cup V(W)=V(G)$. We say that a Hamiltonian path of $G$ is a \emph{concatenation of closable paths of $U$ and $W$} if it is $XE$ or $EX$ for a closable path $X$ of $U$ and a closable path $E$ of $W$. Since $EX$ is the same Hamiltonian path as $X\rv E\rv$, every such path can be written with the closable path of $U$ first.

\para{2-factors.} A \emph{2-factor} of a graph $F$ is a spanning subgraph of $F$ in which every vertex has degree two. Its components are cycles. For a pair $f$ of distinct vertices of $G$ we write $G+f$ for the graph obtained from $G$ by adding $f$ as an edge. If $f$ is an edge of $G$, then $G+f=G$. For a path $A$ of $G$ with at least three vertices and endpoints $a$ and $z$, we write $A+az$ for the cycle of $G+az$ formed by the edges of $A$ and the pair $az$.

\para{Differences.} For two graphs $X$ and $Y$ on vertices of $G$ we define
\[
d(X,Y)=|E(X)\setminus E(Y)|.
\]
Here $X$ and $Y$ may be paths, cycles or 2-factors. If $X$ and $Y$ have the same number of edges, then $d(X,Y)=d(Y,X)$.

\par\medskip\noindent We use the following observation in the proofs of Lemmas \ref{lem:closing} and \ref{lem:cyclic}.

\begin{observation}\label{lem:crossing}
Let $(y_1,\dots,y_n)$ be an ordering of the vertices of $G$. Let $c$ and $c'$ be vertices of $G$ with $\deg(c)+\deg(c')\ge n$. Then at least one of the following holds.
\begin{enumerate}[label=(\roman*),nosep]
\item $c\sim y_1$.
\item $c'\sim y_n$.
\item There is an index $1\le i\le n-1$ with $c\sim y_{i+1}$ and $c'\sim y_i$.
\end{enumerate}
\end{observation}

Indeed, if (i) and (ii) do not hold, then the indices $i$ with $c\sim y_{i+1}$ and the indices $i$ with $c'\sim y_i$ form two subsets of $\{1,\dots,n-1\}$ whose sizes add up to $\deg(c)+\deg(c')\ge n$. So the two subsets have a common element.

\section{Proof of Theorem \ref{thm:main}}\label{sec:proof}

The proof of Theorem \ref{thm:main} rests on Lemma \ref{lem:closing}, Lemma \ref{lem:samecycle}, Proposition \ref{prop:select} and Proposition \ref{prop:stage}. Lemma \ref{lem:closing} gives a backbite that takes a Hamiltonian path to a closable one. Lemma \ref{lem:samecycle} says that in an Ore graph any two closable paths of the same Hamiltonian cycle are at distance at most four. Proposition \ref{prop:select} gives the pair $f$ of vertices and the 2-factor $T$ for a stage. Proposition \ref{prop:stage} gives the backbites of that stage. We prove the two lemmas first.

\begin{lemma}\label{lem:closing}
Let $G$ be a graph on $n$ vertices. Let $P$ be a Hamiltonian path of $G$ whose endpoints are not adjacent and have degrees that add up to at least $n$. Then at each endpoint of $P$ there is a backbite that results in a closable path.
\end{lemma}

\begin{figure}[ht]
\centering
\begin{tikzpicture}[x=1cm,y=1cm]
\node[lab,anchor=east] at (-0.45,0.00) {$P$};
\draw[hp] (0,0) -- (1.9,0); \draw[hp] (1.9,0) -- (2.65,0); \draw[hp] (2.65,0) -- (4.55,0);
\draw[other] (0,0) .. controls (0.66,0.64) and (1.99,0.64) .. (2.65,0);
\draw[other] (1.9,0) .. controls (2.56,-0.64) and (3.89,-0.64) .. (4.55,0);
\node[endp] at (0,0) {}; \node[vtx] at (1.9,0) {}; \node[vtx] at (2.65,0) {}; \node[endp] at (4.55,0) {};
\node[lab] at (0,-0.3) {$p_1$}; \node[lab] at (1.75,-0.3) {$p_i$}; \node[lab] at (2.9,0.3) {$p_{i+1}$}; \node[lab] at (4.55,0.3) {$p_n$};
\begin{scope}[xshift=6.6cm]
\node[lab,anchor=east] at (-0.45,0.00) {$P'$};
\draw[hp] (0,0) -- (1.9,0); \draw[removed] (1.9,0) -- (2.65,0); \draw[hp] (2.65,0) -- (4.55,0);
\draw[hp] (0,0) .. controls (0.66,0.64) and (1.99,0.64) .. (2.65,0);
\draw[other] (1.9,0) .. controls (2.56,-0.64) and (3.89,-0.64) .. (4.55,0);
\node[vtx] at (0,0) {}; \node[endp] at (1.9,0) {}; \node[vtx] at (2.65,0) {}; \node[endp] at (4.55,0) {};
\node[lab] at (0,-0.3) {$p_1$}; \node[lab] at (1.75,-0.3) {$p_i$}; \node[lab] at (2.9,0.3) {$p_{i+1}$}; \node[lab] at (4.55,0.3) {$p_n$};
\end{scope}
\end{tikzpicture}
\caption{The proof of Lemma \ref{lem:closing}. The backbite $\bb{p_1}{p_{i+1}}$ results in a closable path with the closing edge $p_ip_n$.}\label{fig:closing}
\end{figure}
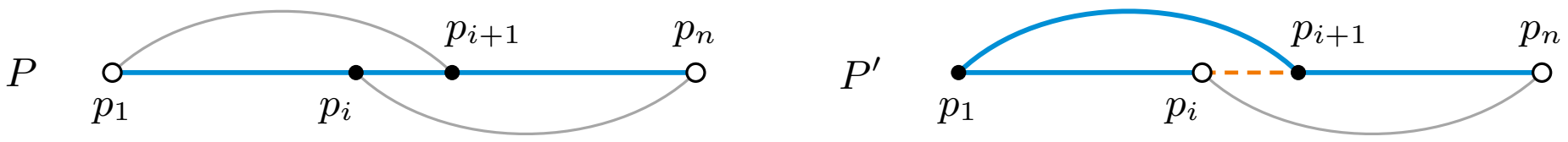

\begin{proof}
Let $P=(p_1,\dots,p_n)$. Reversing $P$ exchanges its endpoints, so it is enough to find such a backbite at $p_1$. We apply Observation \ref{lem:crossing} to the ordering $(p_1,\dots,p_n)$ with $c=p_1$ and $c'=p_n$. Statements (i) and (ii) of that observation do not hold, because $G$ has no loops. So there is an index $1\le i\le n-1$ with $p_1\sim p_{i+1}$ and $p_i\sim p_n$. Since $p_1$ and $p_n$ are not adjacent, we have $i\ne n-1$ and $i\ne 1$. Then $i+1\ge 3$, so there is a backbite $\bb{p_1}{p_{i+1}}$ on $P$. By Observation \ref{obs:backbite}, it results in the Hamiltonian path
\[
(p_i,p_{i-1},\dots,p_1,p_{i+1},\dots,p_n).
\]
Its endpoints $p_i$ and $p_n$ are adjacent, and $n\ge 4$ because $2\le i\le n-2$. So this path is closable. See Figure \ref{fig:closing}.
\end{proof}

Lemma \ref{lem:samecycle} needs the following lemma and observation.

\begin{lemma}\label{lem:rotate}
Let $K$ be a Hamiltonian cycle of $G$. Let $AB$ be a closable path of $K$, where $A$ and $B$ are nonempty sequences, such that $\first(A)$ and $\first(B)$ are adjacent. Then $BA$ is a closable path of $K$ and $\dist(AB,BA)\le 2$.
\end{lemma}

\begin{figure}[ht]
\centering
\begin{tikzpicture}[x=1cm,y=1cm]
\node[lab,anchor=east] at (-0.4,0) {$AB$};
\seg{0}{2.2}{0}{$A$} \draw[hp] (2.2,0)--(3.0,0); \seg{3.0}{5.6}{0}{$B$}
\draw[other] (0,0) .. controls (0.8,0.8) and (2.2,0.8) .. (3.0,0);
\draw[other] (0,0) .. controls (1.2,-1.0) and (4.4,-1.0) .. (5.6,0);
\node[endp] at (0,0) {}; \node[vtx] at (2.2,0) {}; \node[vtx] at (3.0,0) {}; \node[endp] at (5.6,0) {};
\begin{scope}[yshift=-2.0cm]
\node[lab,anchor=east] at (-0.4,0) {$A\rv B$};
\seg{0}{2.2}{0}{$A$} \draw[removed] (2.2,0)--(3.0,0); \seg{3.0}{5.6}{0}{$B$}
\draw[hp] (0,0) .. controls (0.8,0.8) and (2.2,0.8) .. (3.0,0);
\draw[other] (0,0) .. controls (1.2,-1.0) and (4.4,-1.0) .. (5.6,0);
\node[vtx] at (0,0) {}; \node[endp] at (2.2,0) {}; \node[vtx] at (3.0,0) {}; \node[endp] at (5.6,0) {};
\end{scope}
\begin{scope}[yshift=-4.0cm]
\node[lab,anchor=east] at (-0.4,0) {$BA$};
\seg{0}{2.2}{0}{$A$} \draw[removed] (2.2,0)--(3.0,0); \seg{3.0}{5.6}{0}{$B$}
\draw[removed] (0,0) .. controls (0.8,0.8) and (2.2,0.8) .. (3.0,0);
\draw[hp] (0,0) .. controls (1.2,-1.0) and (4.4,-1.0) .. (5.6,0);
\node[vtx] at (0,0) {}; \node[endp] at (2.2,0) {}; \node[endp] at (3.0,0) {}; \node[vtx] at (5.6,0) {};
\end{scope}
\end{tikzpicture}
\caption{Lemma \ref{lem:rotate}. The first backbite adds the edge between the first vertices of $A$ and $B$. The second backbite adds the closing edge of $AB$ and removes the edge that the first one added.}\label{fig:rotate}
\end{figure}
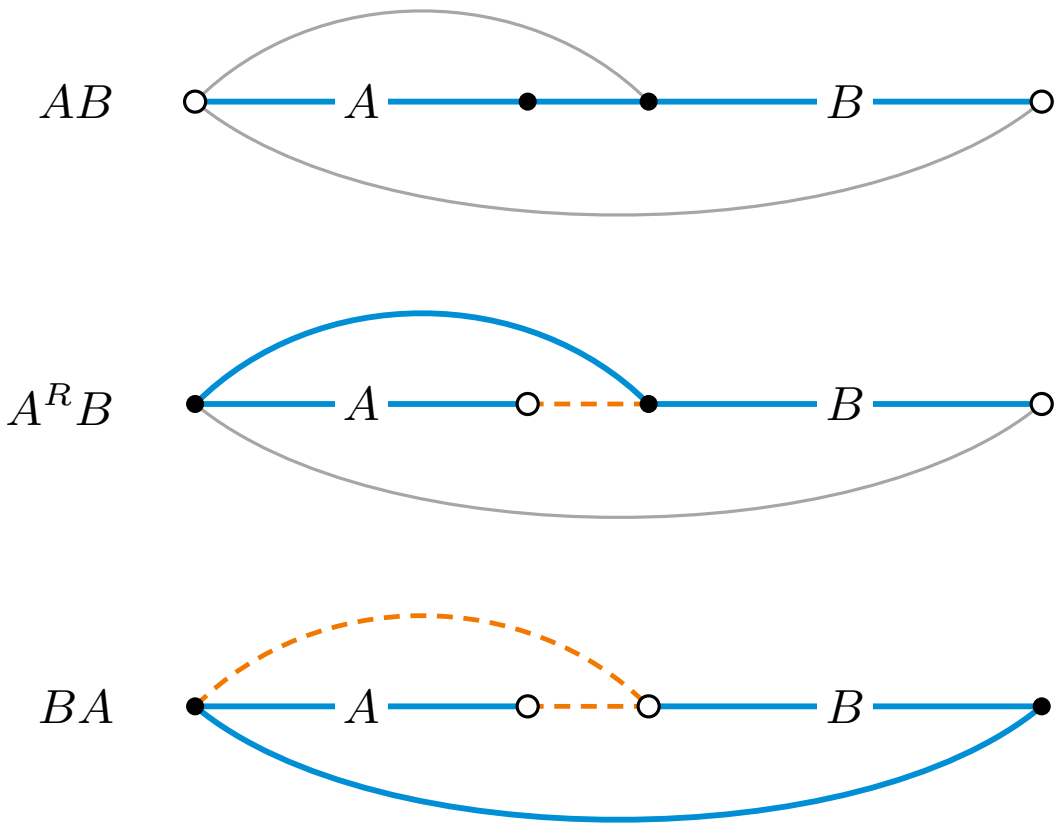

\begin{proof}
The closing edge of $AB$ joins $\last(B)$ and $\first(A)$, and $\last(A)\first(B)$ is an edge of $K$. So $BA$ is a closable path of $K$. If $|A|\ge 2$, the backbite $\bb{\first(A)}{\first(B)}$ on $AB$ results in $A\rv B$. If $|A|=1$, then $A\rv B=AB$. The path $A\rv B$ is the same Hamiltonian path as $B\rv A$. If $|B|\ge 2$, the backbite $\bb{\last(B)}{\first(A)}$ on $B\rv A$ results in $BA$. If $|B|=1$, then $B\rv A=BA$. See Figure \ref{fig:rotate}.
\end{proof}

Let $x$ and $y$ be distinct nonadjacent vertices of an Ore graph $G$. Their neighbourhoods are subsets of $V(G)\setminus\{x,y\}$ and have at least $n$ elements in total. This gives the following observation.

\begin{observation}\label{obs:common}
Every two distinct nonadjacent vertices of an Ore graph have a common neighbour.
\end{observation}

\begin{lemma}\label{lem:samecycle}
Let $G$ be an Ore graph and let $C$ be a Hamiltonian cycle of $G$. Then any two closable paths of $C$ are at distance at most $4$.
\end{lemma}

\begin{proof}
Let $P$ and $P^*$ be closable paths of $C$. A path and its reversal are the same Hamiltonian path. So, reversing $P^*$ if necessary, we may assume that $P=AB$ and $P^*=BA$ for sequences $A$ and $B$, where $A$ may be empty. If $A$ is empty, then $P=P^*$. Otherwise let $x=\first(A)$ and $z=\first(B)$. If $x\sim z$, then $\dist(P,P^*)\le 2$ by Lemma \ref{lem:rotate}. Assume that $x$ and $z$ are not adjacent. By Observation \ref{obs:common} they have a common neighbour $w$. Write $P=A_1B_1$ with $\first(B_1)=w$, and let $P_w=B_1A_1$. Since $x\sim w$, Lemma \ref{lem:rotate} gives $\dist(P,P_w)\le 2$. Write $P_w=A_2B_2$ with $\first(B_2)=z$. Then $B_2A_2=P^*$. Since $w\sim z$, Lemma \ref{lem:rotate} gives $\dist(P_w,P^*)\le 2$. Thus $\dist(P,P^*)\le 4$.
\end{proof}

Now we state the two propositions. The 2-factor $T$ of Proposition \ref{prop:select} is obtained from a Hamiltonian cycle $C$ by removing at most four edges and adding the same number of pairs of vertices. To find them we take a closed trail whose edges are alternately edges of $C$ that are not edges of $D$ and edges of $D$ that are not edges of $C$. The edges of $C$ on the trail are the ones to remove, and the edges of $D$ on the trail are the ones to add. If the trail has at most six edges, we remove and add all of them. Every vertex then loses as many edges as it gains, so the result is a 2-factor of $G$. The trail may be much longer. The number of backbites in Proposition \ref{prop:stage} depends on the number of edges in which $T$ differs from $C$, and it must not depend on $n$. So when the trail has more than six edges, we use only its first five or seven edges. They form a shorter trail that is not closed. We remove its edges of $C$, add its edges of $D$, and add the pair $f$ of its first and last vertex. Every vertex has degree two again. The two vertices of $f$ need not be adjacent in $G$, and this is why $T$ is a 2-factor of $G+f$ and not necessarily of $G$. Property (S2) asks for two more edges of $D$ and not one, because the return from $T$ to a Hamiltonian cycle of $G$ can cost one edge of $D$.

\begin{proposition}\label{prop:select}
Let $C$ and $D$ be two different Hamiltonian cycles of $G$. Then there are a pair $f$ of distinct vertices of $G$ and a 2-factor $T$ of $G+f$ with the following properties.
\begin{enumerate}[label=(S\arabic*),nosep]
\item The pair $f$ is an edge of $T$ and is not an edge of $C$. Every other edge of $T$ that is not an edge of $C$ is an edge of $D$.
\item $|E(T)\cap E(D)|\ge |E(C)\cap E(D)|+2$.
\item Either $T$ has at most two components and $d(C,T)\le 4$, or $T$ has exactly three components and $d(C,T)=3$.
\end{enumerate}
\end{proposition}

\begin{proposition}\label{prop:stage}
Let $G$ be an Ore graph. Let $C$ and $D$ be Hamiltonian cycles of $G$, let $f$ be a pair of distinct vertices of $G$, and let $T$ be a 2-factor of $G+f$ such that \textup{(S1)}, \textup{(S2)} and \textup{(S3)} hold. Let $P$ be a closable path of $C$. Then there are a Hamiltonian cycle $C'$ of $G$ with $|E(C')\cap E(D)|>|E(C)\cap E(D)|$ and a closable path $P'$ of $C'$ with $\dist(P,P')\le 174$.
\end{proposition}

\begin{proof}[Proof of Theorem \ref{thm:main}]
By Ore's theorem \cite{O}, $G$ has a Hamiltonian path. Let $P$ and $Q$ be Hamiltonian paths of $G$. We will show that $\dist(P,Q)\le 174n+6$.

First we pass to cycles. If $P$ is closable, let $P_0=P$. Otherwise the degrees of its endpoints add up to at least $n$, and Lemma \ref{lem:closing} gives a closable Hamiltonian path $P_0$ of $G$ with $\dist(P,P_0)=1$. In both cases $P_0$ is a closable path of a Hamiltonian cycle $C_0$ of $G$. In the same way there is a closable path $Q_0$ of a Hamiltonian cycle $D$ of $G$ with $\dist(Q,Q_0)\le 1$.

Now we define Hamiltonian cycles $C_0,C_1,\dots$ of $G$ and a closable path $P_i$ of each $C_i$. Assume that $C_i$ and $P_i$ are defined and that $C_i\ne D$. By Proposition \ref{prop:select} applied to $C_i$ and $D$, there are a pair $f$ and a 2-factor $T$ of $G+f$ such that (S1), (S2) and (S3) hold. By Proposition \ref{prop:stage}, there are a Hamiltonian cycle $C_{i+1}$ of $G$ with $|E(C_{i+1})\cap E(D)|>|E(C_i)\cap E(D)|$ and a closable path $P_{i+1}$ of $C_{i+1}$ with $\dist(P_i,P_{i+1})\le 174$. The numbers $|E(C_i)\cap E(D)|$ increase with $i$ and are at most $n$. Thus $C_r=D$ for some $r\le n$, and $\dist(P_0,P_r)\le 174n$.

The paths $P_r$ and $Q_0$ are closable paths of $D$. By Lemma \ref{lem:samecycle}, $\dist(P_r,Q_0)\le 4$. Therefore
\[
\dist(P,Q)\le 1+174n+4+1=174n+6.\qedhere
\]
\end{proof}

There remain Propositions \ref{prop:select} and \ref{prop:stage}. Proposition \ref{prop:select} is the shorter one and needs nothing from the other, so we start with it.

\section{2-factors}\label{sec:factors}

The choice of the 2-factor in Section \ref{sec:choice} and the lemma of Section \ref{sec:reconnect} follow the scheme of the proof of Theorem 1 and of Lemma 3 in \cite{KPS}. Those are proved for minimum degree at least $n/2+7$ and at least $n/2+1$, and here we need them under Ore's condition. The repair in Section \ref{sec:repair} uses an operation of Jerrum and Sinclair \cite{JS}, who complete with it a graph in which two vertices are one short of their prescribed degrees. It appears for 2-factors in the appendix of \cite{KPS}. Section \ref{sec:choice} proves Proposition \ref{prop:select}. Sections \ref{sec:repair} to \ref{sec:join} contain three lemmas on 2-factors that are used in Sections \ref{sec:stage}, \ref{sec:merger}, \ref{sec:excess} and \ref{sec:switch}.

\subsection{The choice of the 2-factor}\label{sec:choice}

Let $C$ and $D$ be Hamiltonian cycles of $G$. We call an edge of $G$ \emph{red} if it is an edge of $C$ and not an edge of $D$, and \emph{blue} if it is an edge of $D$ and not an edge of $C$. An \emph{alternating closed trail} of length $\ell$ is a sequence $(v_0,\dots,v_{\ell-1})$ of vertices of $G$, with indices read modulo $\ell$, such that the pairs $v_iv_{i+1}$ are $\ell$ distinct edges, each of them red or blue, and such that $v_{i-1}v_i$ and $v_iv_{i+1}$ have different colours for every $i$. A vertex may occur more than once in the sequence. Since the colours alternate, $\ell$ is even. Since a red edge and a blue edge are different pairs, $\ell\ge 4$.

\begin{lemma}\label{lem:single}
Let $(v_0,\dots,v_{\ell-1})$ be an alternating closed trail of minimum length. Then the following hold.
\begin{enumerate}[label=(\roman*),nosep]
\item If $v_i=v_j$ for two different indices $i$ and $j$, then $j-i$ is odd.
\item There is an index $i$ such that $v_j\ne v_i$ for every index $j\ne i$.
\end{enumerate}
\end{lemma}

\begin{proof}
Proof of (i). Let $0\le i<j\le \ell-1$ be indices such that $j-i$ is even. We show that $v_i\ne v_j$. If $v_i=v_j$, then the edges $v_iv_{i+1},\dots,v_{j-1}v_j$ form a closed sequence. Consecutive edges in it have different colours. The last edge $v_{j-1}v_j$ and the first edge $v_iv_{i+1}$ also have different colours, because $j-1-i$ is odd. So $(v_i,\dots,v_{j-1})$ would be an alternating closed trail of length $j-i<\ell$. There is no such trail, by the choice of $\ell$. Thus $v_i\ne v_j$. End of proof for (i).

Proof of (ii). By (i), no vertex occurs three times. If no vertex occurs twice, then (ii) holds for every index. Assume that some vertex occurs twice. For indices $i\ne j$ with $v_i=v_j$, let $g$ be the number with $1\le g\le \ell-1$ and $j\equiv i+g$ modulo $\ell$. Choose $i$ and $j$ so that $g$ is as small as possible. We may shift the indices so that $i=0$ and $j=g$. Then $v_0=v_g$, and $g$ is odd by (i). Since $v_0v_1$ is an edge, $g\ge 3$. By the choice of $g$, the vertices $v_0,v_1,\dots,v_{g-1}$ are distinct.

We show that (ii) holds for the index $1$. Let $k\ne 1$ be an index. If $0\le k\le g$, then $v_k\ne v_1$, because $v_0,\dots,v_{g-1}$ are distinct and $v_g=v_0$. Let $g<k\le \ell-1$. If $v_k=v_1$, then $k$ is even by (i), and
\[
(v_0,\ v_1=v_k,\ v_{k-1},\ v_{k-2},\ \dots,\ v_{g+1})
\]
would be a closed sequence that returns to $v_g=v_0$. Its edges are $v_0v_1$ and the edges $v_iv_{i+1}$ with $g\le i\le k-1$, so they are distinct. Its colours alternate, because $v_0v_1$ and $v_gv_{g+1}$ have different colours and so do $v_0v_1$ and $v_{k-1}v_k$. So it would be an alternating closed trail of length $1+k-g<\ell$. There is no such trail. Thus $v_k\ne v_1$. End of proof for (ii).
\end{proof}

\begin{figure}[ht]
\centering
\begin{tikzpicture}[x=1cm,y=1cm]
\begin{scope}
\node[lab,anchor=west] at (-0.3,1.75) {Case 2};
\coordinate (a0) at (0,0); \coordinate (a1) at (1.0,1.0); \coordinate (a2) at (2.0,0); \coordinate (a3) at (3.0,1.0); \coordinate (a4) at (4.0,0); \coordinate (a5) at (5.0,1.0);
\draw[removed] (a0)--(a1); \draw[hp] (a1)--(a2); \draw[removed] (a2)--(a3); \draw[hp] (a3)--(a4); \draw[removed] (a4)--(a5);
\draw[pairf] (a0) .. controls (1.5,-1.5) and (5.3,-1.1) .. (a5);
\foreach \p in {a0,a1,a2,a3,a4,a5} \node[vtx] at (\p) {};
\node[lab] at (-0.25,-0.15) {$v_0$}; \node[lab] at (1.0,1.3) {$v_1$}; \node[lab] at (2.0,-0.3) {$v_2$}; \node[lab] at (3.0,1.3) {$v_3$}; \node[lab] at (4.0,-0.3) {$v_4$}; \node[lab] at (5.3,1.1) {$v_5$};
\node[lab] at (3.0,-1.2) {$f$};
\end{scope}
\begin{scope}[xshift=7.0cm]
\node[lab,anchor=west] at (-0.3,1.75) {Case 3};
\coordinate (b0) at (0,0); \coordinate (b1) at (1.0,1.0); \coordinate (b2) at (2.0,0); \coordinate (b3) at (3.0,1.0); \coordinate (b4) at (4.0,0); \coordinate (b5) at (5.0,1.0); \coordinate (b6) at (6.0,0); \coordinate (b7) at (7.0,1.0);
\draw[removed] (b0)--(b1); \draw[hp] (b1)--(b2); \draw[removed] (b2)--(b3); \draw[hp] (b3)--(b4); \draw[removed] (b4)--(b5); \draw[hp] (b5)--(b6); \draw[removed] (b6)--(b7);
\draw[hp] (b0) .. controls (1.5,-1.3) and (5.2,-1.0) .. (b5);
\draw[pairf] (b0) .. controls (1.0,-2.5) and (6.9,-2.1) .. (b7);
\foreach \p in {b0,b1,b2,b3,b4,b5,b6,b7} \node[vtx] at (\p) {};
\node[lab] at (-0.25,-0.15) {$v_0$}; \node[lab] at (1.0,1.3) {$v_1$}; \node[lab] at (2.0,-0.28) {$v_2$}; \node[lab] at (3.0,1.3) {$v_3$}; \node[lab] at (4.0,-0.28) {$v_4$}; \node[lab] at (5.0,1.3) {$v_5$}; \node[lab] at (6.0,-0.3) {$v_6$}; \node[lab] at (7.3,1.1) {$v_7$};
\node[lab] at (4.0,-2.0) {$f$};
\end{scope}
\end{tikzpicture}
\caption{The proof of Proposition \ref{prop:select}. Dashed edges are the red edges that are removed from $C$. Solid edges are edges of $T$. The straight ones are the blue edges that are added. The dotted pair is $f$. In Case 3 the pair $v_0v_5$ is an edge of $C$ and stays in $T$.}\label{fig:select}
\end{figure}
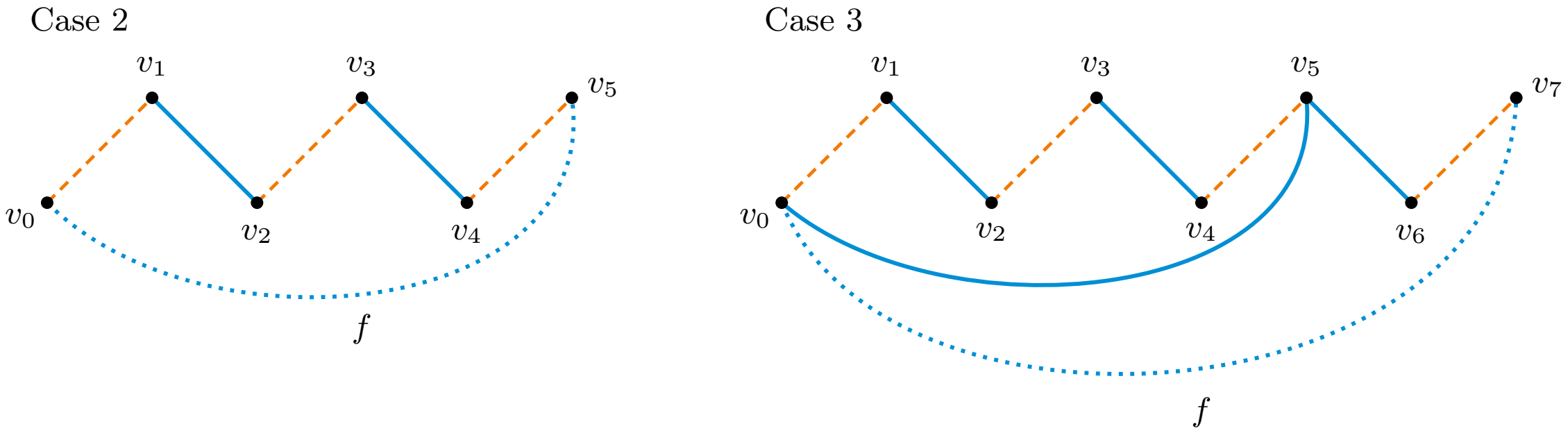

\begin{proof}[Proof of Proposition \ref{prop:select}]
First we show that there is an alternating closed trail. Every vertex has degree two in $C$ and degree two in $D$, and an edge of both cycles counts in both. So every vertex is in as many red edges as blue edges. Since $C\ne D$, there is a red edge. Consider the sequences $(v_0,\dots,v_k)$ of vertices such that the pairs $v_iv_{i+1}$ with $0\le i\le k-1$ are distinct edges, each red or blue, the edge $v_0v_1$ is red, and $v_{i-1}v_i$ and $v_iv_{i+1}$ have different colours for $1\le i\le k-1$. Choose one with $k$ as large as possible. Let $c$ be the colour of $v_{k-1}v_k$. We count the edges of the sequence at $v_k$. Every index $0<i<k$ with $v_i=v_k$ gives one red edge and one blue edge. The index $k$ gives one edge of colour $c$. If $v_0=v_k$, the index $0$ gives one red edge. If $v_k\ne v_0$, or if $v_k=v_0$ and $c$ is red, then the sequence has more edges of colour $c$ at $v_k$ than edges of the other colour. Then some edge at $v_k$ of the other colour is not an edge of the sequence, and adding it gives a longer sequence. This is not possible by the choice of $k$. Thus $v_k=v_0$ and $c$ is blue, and $(v_0,\dots,v_{k-1})$ is an alternating closed trail.

Let $(v_0,\dots,v_{\ell-1})$ be an alternating closed trail of minimum length. By Lemma \ref{lem:single}(ii) some vertex occurs exactly once in it. Its two edges in the trail are consecutive, so one of them is red. We choose the first index and the direction of the trail so that $v_0$ occurs exactly once and $v_0v_1$ is red. Then $v_iv_{i+1}$ is red for even $i$ and blue for odd $i$. See Figure \ref{fig:select}.

In each of the three cases below, $T$ is obtained from $C$ by removing a set of red edges and adding a set of blue edges and the pair $f$. We note three facts for such a $T$. A red edge is not an edge of $D$ and a blue edge is an edge of $D$, so $|E(T)\cap E(D)|$ is at least $|E(C)\cap E(D)|$ plus the number of blue edges added. The number $d(C,T)$ is the number of red edges removed. Removing $k$ edges from $C$ leaves $k$ paths, and adding edges does not increase the number of components, so $T$ has at most $d(C,T)$ components.

\case{1} $\ell\le 6$. Then $\ell=4$ or $\ell=6$. Let $T$ be obtained from $C$ by removing the red edges of the trail and adding the blue edges of the trail, and let $f=v_1v_2$. For every index $i$, one of the two trail edges $v_{i-1}v_i$ and $v_iv_{i+1}$ at $v_i$ is removed and the other is added. The trail edges are distinct, so every vertex has degree two in $T$. Thus $T$ is a 2-factor of $G$. It has $\ell/2\ge 2$ blue edges that $C$ does not have, so (S1) and (S2) hold. Also $d(C,T)=\ell/2\le 3$ and $T$ has at most $\ell/2$ components. If $T$ has three components, then $d(C,T)=3$. So (S3) holds. End of Case 1.

\case{2} $\ell\ge 8$ and $v_0v_5\notin E(C)$. Since $v_0$ occurs once, $v_0\ne v_5$. Let $f=v_0v_5$, and let
\[
T=\bigl(C-\{v_0v_1,\ v_2v_3,\ v_4v_5\}\bigr)+\{v_1v_2,\ v_3v_4,\ f\}.
\]
The blue edges $v_1v_2$ and $v_3v_4$ do not contain $v_0$, so the three added pairs are distinct, and none of them is an edge of $C$. For each index $1\le i\le 4$, one trail edge at $v_i$ is removed and one is added. At $v_0$ the edge $v_0v_1$ is removed and $f$ is added, and at the index $5$ the edge $v_4v_5$ is removed and $f$ is added. So every vertex has degree two in $T$, and $T$ is a 2-factor of $G+f$. Two blue edges are added and $d(C,T)=3$. Thus (S1), (S2) and (S3) hold. End of Case 2.

\case{3} $\ell\ge 8$ and $v_0v_5\in E(C)$. Let $f=v_0v_7$, and let
\[
T=\bigl(C-\{v_0v_1,\ v_2v_3,\ v_4v_5,\ v_6v_7\}\bigr)+\{v_1v_2,\ v_3v_4,\ v_5v_6,\ f\}.
\]
We show that $T$ is a 2-factor of $G+f$ with at most two components.

The edges $v_0v_1$, $v_0v_5$ and $v_4v_5$ are edges of $C$. By Lemma \ref{lem:single}(i), $v_1\ne v_5$, and $v_4\ne v_0$ because $v_0$ occurs once. So $v_1$, $v_0$, $v_5$, $v_4$ are consecutive on $C$ in this order, and the two neighbours of $v_0$ in $C$ are $v_1$ and $v_5$. Since $C$ has the four distinct red edges of the display, $C$ is not a triangle, so $v_1\ne v_4$. Since $v_0$ occurs once, $v_7\ne v_0$. Since $v_7\ne v_1$ and $v_7\ne v_5$ by Lemma \ref{lem:single}(i), the pair $f$ is not an edge of $C$.

Next, the red edges $v_2v_3$ and $v_6v_7$ do not contain $v_0$ or $v_5$. For $v_0$ this holds because $v_0$ occurs once. Also $v_3\ne v_5$ and $v_7\ne v_5$ by Lemma \ref{lem:single}(i), and $v_6\ne v_5$ because $v_5v_6$ is an edge. Finally $v_2\ne v_5$, because the neighbours of $v_5$ in $C$ are $v_0$ and $v_4$, and $v_3$ is neither of them.

Let $C^-$ be the path obtained from $C$ by deleting the vertices $v_0$ and $v_5$. Its endpoints are $v_1$ and $v_4$, and $v_2v_3$ and $v_6v_7$ are edges of $C^-$. Removing $v_2v_3$ from $C^-$ leaves two paths. Their endpoints are $v_1$, $v_4$, $v_2$ and $v_3$. These four vertices are distinct. Indeed, $v_1\ne v_3$ and $v_2\ne v_4$ by Lemma \ref{lem:single}(i), consecutive vertices of the trail are distinct, and $v_1\ne v_4$ was shown above. Let
\[
J=\bigl(C^--v_2v_3\bigr)+\{v_1v_2,\ v_3v_4\}.
\]
The two added edges are blue, so they are not edges of $C^-$. Thus every vertex of $J$ has degree two, and $J$ has at most two components. The edge $v_6v_7$ is an edge of $J$. Replacing it by the path $(v_6,v_5,v_0,v_7)$ gives a graph in which every vertex of $G$ has degree two, with as many components as $J$. This graph has the edge set
\[
\bigl(E(J)\setminus\{v_6v_7\}\bigr)\cup\{v_5v_6,\ v_0v_5,\ f\},
\]
which is the edge set of $T$. So $T$ is a 2-factor of $G+f$ with at most two components. Three blue edges are added and $d(C,T)=4$. Thus (S1), (S2) and (S3) hold. End of Case 3.
\end{proof}

\subsection{Repairing the pair \texorpdfstring{$f$}{f}}\label{sec:repair}

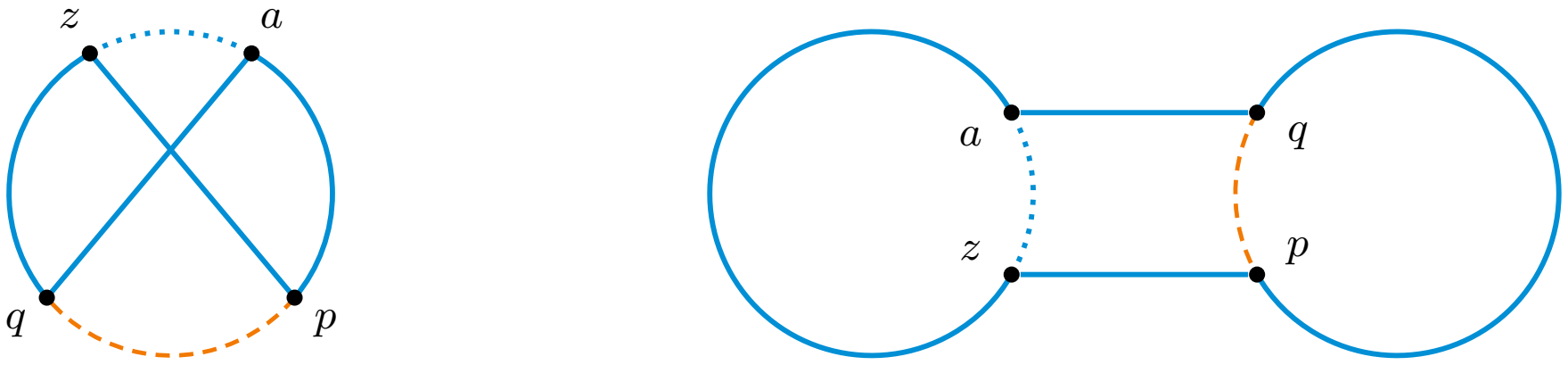
\begin{figure}[ht]
\centering
\begin{tikzpicture}[x=1cm,y=1cm]
\begin{scope}
\draw[hp] (60:1.2) arc (60:-40:1.2);
\draw[hp] (220:1.2) arc (220:120:1.2);
\draw[pairf] (120:1.2) arc (120:60:1.2);
\draw[removed] (-40:1.2) arc (-40:-140:1.2);
\draw[hp] (60:1.2) -- (220:1.2); \draw[hp] (120:1.2) -- (-40:1.2);
\node[vtx] at (60:1.2) {}; \node[vtx] at (120:1.2) {}; \node[vtx] at (-40:1.2) {}; \node[vtx] at (220:1.2) {};
\node[lab] at (60:1.5) {$a$}; \node[lab] at (120:1.5) {$z$}; \node[lab] at (-40:1.5) {$p$}; \node[lab] at (220:1.5) {$q$};
\end{scope}
\begin{scope}[xshift=5.2cm]
\draw[hp] (30:1.2) arc (30:330:1.2);
\draw[pairf] (-30:1.2) arc (-30:30:1.2);
\node[vtx] (a) at (30:1.2) {}; \node[vtx] (z) at (-30:1.2) {};
\node[lab] at (30:0.85) {$a$}; \node[lab] at (-30:0.85) {$z$};
\begin{scope}[xshift=3.9cm]
\draw[hp] (150:1.2) arc (150:-150:1.2);
\draw[removed] (150:1.2) arc (150:210:1.2);
\node[vtx] (q) at (150:1.2) {}; \node[vtx] (p) at (210:1.2) {};
\node[lab] at (150:0.85) {$q$}; \node[lab] at (210:0.85) {$p$};
\end{scope}
\draw[hp] (a) -- (q);
\draw[hp] (z) -- (p);
\end{scope}
\end{tikzpicture}
\caption{Lemma \ref{lem:repair}. The dotted pair $az$ and the dashed edge $pq$ are removed, and the edges $aq$ and $zp$ are added. On the left $pq$ is in the component of $az$. On the right it is in another component.}\label{fig:repair}
\end{figure}

The next lemma replaces a pair of nonadjacent vertices in a 2-factor by edges of $G$. See Figure \ref{fig:repair}.

\begin{lemma}\label{lem:repair}
Let $G$ be a graph on $n$ vertices. Let $a$ and $z$ be distinct nonadjacent vertices of $G$ with $\deg(a)+\deg(z)\ge n$. Let $T$ be a 2-factor of $G+az$ that contains the edge $az$. Orient every component of $T$, so that every vertex $x$ has a successor $\sigma(x)$ in its component, and choose the orientation so that $\sigma(z)=a$. Then there is a vertex $p$ such that, with $q=\sigma(p)$, the vertices $a$, $z$, $p$, $q$ are distinct, $z\sim p$, $a\sim q$, and
\[
T'=\bigl(T-\{az,\ pq\}\bigr)+\{aq,\ zp\}
\]
is a 2-factor of $G$. If $pq$ is in the component of $T$ that contains $az$, then $T'$ has as many components as $T$. Otherwise $T'$ has one component fewer than $T$.
\end{lemma}

\begin{proof}
Let $N(z)$ be the set of neighbours of $z$ in $G$, and let $M$ be the set of vertices $x$ with $a\sim\sigma(x)$. Then $|N(z)|+|M|=\deg(z)+\deg(a)\ge n$. The vertex $z$ is not in $N(z)$, and it is not in $M$, because $\sigma(z)=a$. So both sets are subsets of a set of size $n-1$, and they have a common element $p$. Let $q=\sigma(p)$. Then $z\sim p$ and $a\sim q$.

We check that $a$, $z$, $p$, $q$ are distinct. We have $p\ne z$ and $q\ne a$ because $z\sim p$ and $a\sim q$, and $p\ne a$ and $q\ne z$ because $a$ and $z$ are not adjacent. Also $p\ne q$. Thus $pq$ is an edge of $T$ other than $az$. The edge $aq$ is not an edge of $T$. Indeed, the neighbours of $a$ in $T$ are $z$ and $\sigma(a)$, and $q=\sigma(a)$ would give $p=a$. In the same way $zp$ is not an edge of $T$. So $T'$ is a spanning subgraph of $G$ in which every vertex has degree two.

It remains to count the components. Assume first that $pq$ is in the component $K$ of $T$ that contains $az$. In the orientation, $K$ runs from $a$ to $p$, then to $q$, then on to $z$, and back to $a$. Removing $az$ and $pq$ leaves a path from $a$ to $p$ and a path from $q$ to $z$. The edges $zp$ and $aq$ join them to one cycle. Assume now that $pq$ is in another component $K'$. Removing $az$ from $K$ leaves a path from $a$ to $z$, and removing $pq$ from $K'$ leaves a path from $q$ to $p$. The edges $zp$ and $aq$ join them to one cycle.
\end{proof}

\subsection{Reconnecting a 2-factor}\label{sec:reconnect}

\begin{figure}[ht]
\centering
\begin{tikzpicture}[x=1cm,y=1cm]
\begin{scope}
\node[lab] at (1.4,1.55) {Case 1};
\draw[hp] (30:0.9) arc (30:330:0.9); \draw[removed] (-30:0.9) arc (-30:30:0.9);
\node[vtx] (r1) at (30:0.9) {}; \node[vtx] (c1) at (-30:0.9) {};
\begin{scope}[xshift=2.8cm]
\draw[hp] (150:0.9) arc (150:-150:0.9); \draw[removed] (150:0.9) arc (150:210:0.9);
\node[vtx] (r2) at (150:0.9) {}; \node[vtx] (c2) at (210:0.9) {};
\end{scope}
\draw[hp] (r1)--(r2); \draw[hp] (c1)--(c2);
\node[lab] at ($(r1)+(0.05,0.3)$) {$r_1$}; \node[lab] at ($(c1)+(0.05,-0.3)$) {$c_1$}; \node[lab] at ($(r2)+(-0.05,0.3)$) {$r_2$}; \node[lab] at ($(c2)+(-0.05,-0.3)$) {$c_2$};
\node[lab] at (0,0) {$K_1$}; \node[lab] at (2.8,0) {$K_2$};
\end{scope}
\begin{scope}[xshift=5.0cm]
\node[lab] at (1.4,1.55) {Case 2};
\draw[hp] (30:0.9) arc (30:330:0.9); \draw[removed] (-30:0.9) arc (-30:30:0.9);
\node[vtx] (r1) at (30:0.9) {}; \node[vtx] (c1) at (-30:0.9) {};
\begin{scope}[xshift=2.8cm]
\draw[hp] (150:0.9) arc (150:-150:0.9); \draw[removed] (150:0.9) arc (150:210:0.9);
\node[vtx] (r2) at (150:0.9) {}; \node[vtx] (c2) at (210:0.9) {};
\end{scope}
\draw[hp] (r1)--(c2); \draw[hp] (c1)--(r2);
\node[lab] at ($(r1)+(0.05,0.3)$) {$r_1$}; \node[lab] at ($(c1)+(0.05,-0.3)$) {$c_1$}; \node[lab] at ($(r2)+(-0.05,0.3)$) {$r_2$}; \node[lab] at ($(c2)+(-0.05,-0.3)$) {$c_2$};
\node[lab] at (0,0) {$K_1$}; \node[lab] at (2.8,0) {$K_2$};
\end{scope}
\begin{scope}[xshift=10.2cm]
\node[lab] at (-0.9,1.55) {Case 3.3};
\draw[hp] (50:0.9) arc (50:350:0.9); \draw[removed] (-10:0.9) arc (-10:50:0.9);
\node[vtx] (r1) at (50:0.9) {}; \node[vtx] (c1) at (-10:0.9) {};
\begin{scope}[xshift=3.6cm]
\draw[hp] (130:0.9) arc (130:-170:0.9); \draw[removed] (130:0.9) arc (130:190:0.9);
\node[vtx] (r2) at (130:0.9) {}; \node[vtx] (c2) at (190:0.9) {};
\end{scope}
\begin{scope}[xshift=1.8cm,yshift=2.0cm]
\draw[hp] (240:0.9) arc (240:-60:0.9); \draw[removed] (240:0.9) arc (240:300:0.9);
\node[vtx] (x) at (240:0.9) {}; \node[vtx] (y) at (300:0.9) {};
\node[lab] at (0,0) {$K_3$};
\end{scope}
\draw[hp] (r1)--(x); \draw[hp] (r2)--(y); \draw[hp] (c1)--(c2);
\node[lab] at ($(r1)+(-0.3,0.2)$) {$r_1$}; \node[lab] at ($(c1)+(0.1,-0.3)$) {$c_1$}; \node[lab] at ($(r2)+(0.3,0.2)$) {$r_2$}; \node[lab] at ($(c2)+(-0.1,-0.3)$) {$c_2$};
\node[lab] at ($(x)+(-0.3,0.05)$) {$x$}; \node[lab] at ($(y)+(0.3,0.05)$) {$y$};
\node[lab] at (0,0) {$K_1$}; \node[lab] at (3.6,0) {$K_2$};
\end{scope}
\end{tikzpicture}
\caption{Lemma \ref{lem:reconnect}. Dashed edges are removed and the straight edges are added. In Case 3.3 the three components $K_1$, $K_2$ and $K_3$ become one cycle.}\label{fig:reconnect}
\end{figure}
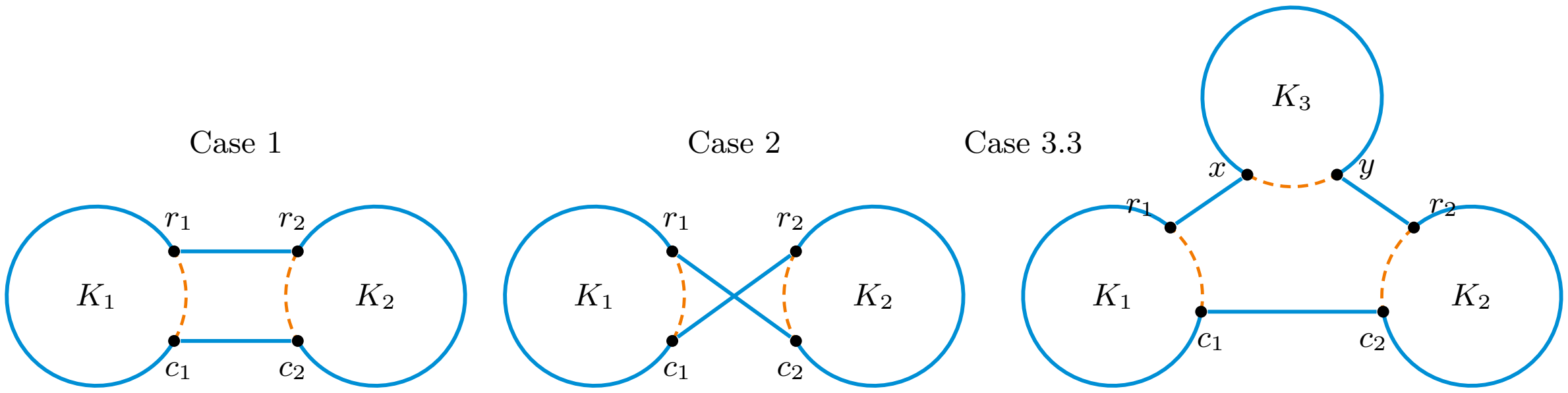

The next lemma joins two components of a 2-factor. The number of edges of $D$ in the 2-factor does not decrease. In one outcome it joins three components, and for that outcome the statement describes the new cycle. See Figure \ref{fig:reconnect}.

\begin{lemma}\label{lem:reconnect}
Let $G$ be an Ore graph and let $D$ be a Hamiltonian cycle of $G$. Let $f$ be a pair of distinct vertices of $G$ and let $T$ be a 2-factor of $G+f$. Let $c_1c_2$ be an edge of $D$ such that $c_1$ and $c_2$ are in different components $K_1$ and $K_2$ of $T$. For $i=1,2$ let $r_i$ be a vertex with $r_ic_i\in E(T)\setminus E(D)$. Orient every component of $T$ other than $K_1$ and $K_2$. Then there is a 2-factor $T'$ of $G+f$ with the following properties.
\begin{enumerate}[label=(\roman*),nosep]
\item Every edge of $T'$ that is not an edge of $T$ is an edge of $G$, and $d(T,T')\le 3$.
\item $|E(T')\cap E(D)|\ge |E(T)\cap E(D)|$.
\item One of the following holds.
\begin{enumerate}[label=(\alph*),nosep]
\item $T'$ has a component with vertex set $V(K_1)\cup V(K_2)$, and its other components are the components of $T$ other than $K_1$ and $K_2$.
\item There are a component $K_3$ of $T$ other than $K_1$ and $K_2$ and an edge $xy$ of $K_3$, where $y$ is the successor of $x$ in the orientation of $K_3$, such that
\[
T'=\bigl(T-\{r_1c_1,\ r_2c_2,\ xy\}\bigr)+\{r_1x,\ r_2y,\ c_1c_2\}.
\]
For $i=1,2$ let $X_i$ be the path $K_i-r_ic_i$, written with $\first(X_i)=c_i$ and $\last(X_i)=r_i$, and let $X_3$ be the path $K_3-xy$, written with $\first(X_3)=x$ and $\last(X_3)=y$. Then $X_1X_3X_2\rv$ is a closable path of a component of $T'$, and the other components of $T'$ are the components of $T$ other than $K_1$, $K_2$ and $K_3$.
\end{enumerate}
\end{enumerate}
\end{lemma}

Note that vertices $r_1$ and $r_2$ as in the lemma always exist. The vertex $c_i$ is in two edges of $D$. One of them is $c_1c_2$, which is not an edge of $T$. So at most one of the two edges of $T$ at $c_i$ is an edge of $D$.

\begin{proof}
The vertices $r_1$, $c_1$, $r_2$, $c_2$ are distinct, since $r_1,c_1\in V(K_1)$ and $r_2,c_2\in V(K_2)$. For $i=1,2$ let $X_i$ be the path $K_i-r_ic_i$ written from $c_i$ to $r_i$.

\case{1} $r_1\sim r_2$. Let $T'=(T-\{r_1c_1,r_2c_2\})+\{r_1r_2,c_1c_2\}$. Then $X_1X_2\rv$ is a closable path of a component of $T'$, with closing edge $c_2c_1$. So (iii)(a) holds. The two added edges are edges of $G$, and $c_1c_2$ is an edge of $D$. The two removed edges are not edges of $D$. So (i) and (ii) hold. End of Case 1.

Assume from now on that $r_1$ and $r_2$ are not adjacent. Then $\deg(r_1)+\deg(r_2)\ge n$. Orient $K_1$ so that $\sigma(r_1)=c_1$ and orient $K_2$ so that $\sigma(c_2)=r_2$, where $\sigma(v)$ is the successor of $v$ in its component. Let $M$ be the set of vertices $\sigma(v)$ with $v\sim r_1$, and let $N(r_2)$ be the set of neighbours of $r_2$. Then $|M|+|N(r_2)|\ge n$.

\case{2} $M$ and $N(r_2)$ are disjoint. Then every vertex is in $M$ or in $N(r_2)$. The vertex $c_1=\sigma(r_1)$ is not in $M$, so $r_2\sim c_1$. The vertex $r_2=\sigma(c_2)$ is not in $N(r_2)$, so it is in $M$, and $r_1\sim c_2$. Let $T'=(T-\{r_1c_1,r_2c_2\})+\{r_1c_2,r_2c_1\}$. Then $X_1X_2$ is a closable path of a component of $T'$, with closing edge $r_2c_1$. So (iii)(a) holds. The added edges are edges of $G$ and the removed edges are not edges of $D$. So (i) and (ii) hold. End of Case 2.

\case{3} $M$ and $N(r_2)$ have a common vertex $y$. Let $x$ be the vertex with $\sigma(x)=y$. Then $r_1\sim x$, $r_2\sim y$, and $xy$ is an edge of $T$. So $x\ne r_1$ and $y\ne r_2$. Since $r_1$ and $r_2$ are not adjacent, $y\ne r_1$ and $x\ne r_2$. It follows that $y\ne c_1$ and $x\ne c_2$. We define
\[
T'=\bigl(T-\{r_1c_1,\ r_2c_2,\ xy\}\bigr)+\{r_1x,\ r_2y,\ c_1c_2\},
\]
where an edge that is both removed and added stays in $T'$. This happens only for $r_1c_1$ when $x=c_1$, and for $r_2c_2$ when $y=c_2$. The removed edges $r_1c_1$ and $r_2c_2$ are not edges of $D$, and the added edge $c_1c_2$ is an edge of $D$ that is not an edge of $T$. So (i) and (ii) hold once we know that $T'$ is a 2-factor. We show this and (iii) in three cases.

\case{3.1} $xy$ is an edge of $K_1$. In the orientation, $K_1$ runs from $c_1$ to $x$, then to $y$, then on to $r_1$, and back to $c_1$. If $x\ne c_1$, write $X_1=X'X''$ with $\last(X')=x$ and $\first(X'')=y$. Then $X'(X'')\rv X_2\rv$ is a closable path of a component of $T'$, with the junctions $xr_1$ and $yr_2$ and the closing edge $c_2c_1$. If $x=c_1$, then $T'=(T-\{r_2c_2,c_1y\})+\{r_2y,c_1c_2\}$. The path $K_1-c_1y$ is $X''(c_1)$, where $X''$ runs from $y$ to $r_1$. Then $X''(c_1)X_2$ is a closable path of a component of $T'$, with the junction $c_1c_2$ and the closing edge $r_2y$. In both cases (iii)(a) holds. End of Case 3.1.

\case{3.2} $xy$ is an edge of $K_2$. This case is similar to Case 3.1, so we omit it. End of Case 3.2.

\case{3.3} $xy$ is an edge of a component $K_3$ other than $K_1$ and $K_2$. Then the six vertices $r_1$, $c_1$, $r_2$, $c_2$, $x$, $y$ are distinct, and $X_1X_3X_2\rv$ is a closable path of a component of $T'$, with the junctions $r_1x$ and $yr_2$ and the closing edge $c_2c_1$. So (iii)(b) holds. End of Case 3.3.
\end{proof}

\subsection{Joining two cycles along an edge of \texorpdfstring{$C$}{C}}\label{sec:join}

\begin{lemma}\label{lem:join}
Let $C$ be a Hamiltonian cycle of $G$, and let $T$ be a 2-factor of $G$ with exactly two components $L$ and $K$. Then there are a closable path $L'$ of $L$ and a closable path $K'$ of $K$ such that $L'K'$ is a Hamiltonian path of $G$ with
\[
d(L'K',C)=d(T,C)-2.
\]
\end{lemma}

\begin{proof}
Since $C$ is a Hamiltonian cycle, it has an edge $xy$ with $x\in V(L)$ and $y\in V(K)$. The vertex $x$ is in two edges of $C$, and one of them is $xy$, which is not an edge of $L$. So some edge $e_x$ of $L$ at $x$ is not an edge of $C$. In the same way some edge $e_y$ of $K$ at $y$ is not an edge of $C$. Let $L'$ be the path $L-e_x$, read so that $\last(L')=x$, and let $K'$ be the path $K-e_y$, read so that $\first(K')=y$. Then $L'K'$ is a Hamiltonian path of $G$ with the edge set $(E(T)\setminus\{e_x,e_y\})\cup\{xy\}$. Since $e_x$ and $e_y$ are not edges of $C$ and $xy$ is, the statement follows.
\end{proof}

\section{One stage}\label{sec:stage}

In this section we prove Proposition \ref{prop:stage}. The proof uses Lemma \ref{lem:closing}, the three lemmas on 2-factors of Sections \ref{sec:repair} to \ref{sec:join}, and the following three lemmas on backbites. Lemmas \ref{lem:merger} and \ref{lem:completion} are proved in Section \ref{sec:merger}, and Lemma \ref{lem:excess} is proved in Section \ref{sec:excess}.

\begin{lemma}\label{lem:excess}
Let $G$ be an Ore graph, let $C$ be a Hamiltonian cycle of $G$, and let $P$ be a closable path of $C$. Let $Q$ be a Hamiltonian path of $G$ with $d(Q,C)\le 4$. Then $\dist(P,Q)\le 140$.
\end{lemma}

\begin{lemma}\label{lem:merger}
Let $G$ be an Ore graph. Let $T$ be a 2-factor of $G$ with exactly two components $U$ and $W$, and let $H$ be a Hamiltonian cycle of $G$ with $d(T,H)\le 3$. Let $Z$ be a Hamiltonian path of $G$ that is a concatenation of closable paths of $U$ and $W$. Then there is a closable path $H'$ of $H$ with $\dist(Z,H')\le 33$.
\end{lemma}

\begin{lemma}\label{lem:completion}
Let $G$ be an Ore graph and let $D$ be a Hamiltonian cycle of $G$. Let $AS$ be a Hamiltonian path of $G$, where $A$ has at least three vertices and $S$ is a closable path of a cycle $K_S$ of $G$. Let $a=\first(A)$ and $z=\last(A)$, and let $T$ be the 2-factor of $G+az$ with the components $A+az$ and $K_S$. Then there are a Hamiltonian cycle $H$ of $G$ with $|E(H)\cap E(D)|\ge |E(T)\cap E(D)|-1$ and a closable path $H'$ of $H$ with $\dist(AS,H')\le 34$.
\end{lemma}

\begin{proof}[Proof of Proposition \ref{prop:stage}]
We say that an edge is \emph{outside $C$} if it is not an edge of $C$. We must find a Hamiltonian cycle $C'$ of $G$ that has more edges of $D$ than $C$ has, and a closable path $P'$ of $C'$ with $\dist(P,P')\le 174$. By (S3) there are two cases.

\case{1} $T$ has at most two components and $d(C,T)\le 4$. First we replace $T$ by a 2-factor $T_0$ of $G$ with at most two components such that
\begin{equation}\label{eq:T0}
|E(T_0)\cap E(D)|>|E(C)\cap E(D)|\quad\text{and}\quad d(C,T_0)\le 5.
\end{equation}
If $f$ is an edge of $G$, let $T_0=T$. Then \eqref{eq:T0} holds by (S2) and (S3). Assume that $f$ is not an edge of $G$, and write $f=az$. By (S1), $az$ is an edge of $T$. Since $G$ is an Ore graph, $\deg(a)+\deg(z)\ge n$. By Lemma \ref{lem:repair} there is an edge $pq$ of $T$ such that $T_0=(T-\{az,pq\})+\{aq,zp\}$ is a 2-factor of $G$ with at most as many components as $T$. The pair $az$ is not an edge of $D$ and not an edge of $C$. So $T_0$ has all the edges of $D$ that $T$ has, except possibly $pq$, and all the edges of $C$ that $T$ has, except possibly $pq$. By (S2) and (S3), \eqref{eq:T0} holds.

\case{1.1} $T_0$ has one component. Then $T_0$ is a Hamiltonian cycle of $G$. By \eqref{eq:T0} it is not $C$, so it has an edge $e$ outside $C$. Let $P'$ be the path $T_0-e$. Then $d(P',C)\le 4$ by \eqref{eq:T0}. By Lemma \ref{lem:excess}, $\dist(P,P')\le 140$. We take $C'=T_0$. End of Case 1.1.

\case{1.2} $T_0$ has two components $U$ and $W$. By Lemma \ref{lem:join} there is a Hamiltonian path $Z$ of $G$ that is a concatenation of closable paths of $U$ and $W$, with $d(Z,C)=d(T_0,C)-2\le 3$. By Lemma \ref{lem:excess}, $\dist(P,Z)\le 140$.

Since $D$ is a Hamiltonian cycle, it has an edge $c_1c_2$ with $c_1\in V(U)$ and $c_2\in V(W)$. We apply Lemma \ref{lem:reconnect} to $T_0$, which is a 2-factor of $G+f$. There is no third component, so (iii)(a) of that lemma holds, and the 2-factor $T'$ that it gives has one component. By (i) of that lemma, $T'$ is a Hamiltonian cycle of $G$ with $d(T_0,T')\le 3$. By (ii) and \eqref{eq:T0}, $T'$ has more edges of $D$ than $C$ has. By Lemma \ref{lem:merger} with $T_0$ and $T'$ in the roles of $T$ and $H$, there is a closable path $P'$ of $T'$ with $\dist(Z,P')\le 33$. We take $C'=T'$. Then $\dist(P,P')\le 173$. End of Case 1.2.

\case{2} $T$ has exactly three components and $d(C,T)=3$. Three edges of $C$ are not edges of $T$. Removing them from $C$ leaves three paths, and $T$ consists of these three paths and three more edges. Every vertex is on one of the three paths, so every component of $T$ contains at least one of them. Since $T$ has three components, every component of $T$ contains exactly one of the three paths. It is a cycle, so it consists of that path and of one edge that joins the endpoints of the path. In particular each of the three paths has at least three vertices. By (S1), one of the three edges that close the paths is $f$, and the other two are edges of $D$.

Let $A$ be the path that is closed by $f$. Since $D$ is a Hamiltonian cycle, it has an edge $c_1c_2$ with $c_1\in V(A)$ and $c_2\notin V(A)$. Let $V$ be the path that contains $c_2$, and let $W$ be the third path. We choose the direction of $C$ and write the three paths as sequences
\[
A=(a_-,\dots,a_+),\qquad W=(w_-,\dots,w_+),\qquad V=(v_-,\dots,v_+)
\]
so that $AWV$ is a closable path of $C$. Then the three edges of $C$ that are not edges of $T$ are $a_+w_-$, $w_+v_-$ and $v_+a_-$. We have $f=a_-a_+$, and the edges $w_-w_+$ and $v_-v_+$ are edges of $D$. The components of $T$ are $K_A=A+a_-a_+$, $K_W=W+w_-w_+$ and $K_V=V+v_-v_+$. The edges of $T$ outside $C$ are $f$, $w_-w_+$ and $v_-v_+$. See Figure \ref{fig:blocks}.

\begin{figure}[ht]
\centering
\begin{tikzpicture}[x=1cm,y=1cm]
\draw[hp] (150:1.5) arc (150:50:1.5);
\draw[removed] (50:1.5) arc (50:30:1.5);
\draw[hp] (30:1.5) arc (30:-70:1.5);
\draw[removed] (-70:1.5) arc (-70:-90:1.5);
\draw[hp] (-90:1.5) arc (-90:-190:1.5);
\draw[removed] (-190:1.5) arc (-190:-210:1.5);
\draw[pairf] (150:1.5) -- (50:1.5);
\draw[hp] (30:1.5) -- (-70:1.5);
\draw[hp] (-90:1.5) -- (-190:1.5);
\foreach \t in {150,50,30,-70,-90,-190} \node[vtx] at (\t:1.5) {};
\node[lab] at (150:1.85) {$a_-$}; \node[lab] at (52:1.85) {$a_+$}; \node[lab] at (27:1.9) {$w_-$}; \node[lab] at (-68:1.85) {$w_+$}; \node[lab] at (-93:1.85) {$v_-$}; \node[lab] at (171:1.9) {$v_+$};
\node[lab] at (100:1.8) {$A$}; \node[lab] at (-20:1.8) {$W$}; \node[lab] at (-140:1.8) {$V$};
\node[lab] at (100:0.75) {$f$};
\end{tikzpicture}
\caption{Case 2 in the proof of Proposition \ref{prop:stage}. The cycle $C$ is drawn as a circle. The dashed edges are the three edges of $C$ that are not edges of $T$. The three components of $T$ are the paths $A$, $W$ and $V$, each closed by a chord. The dotted chord is the pair $f$.}\label{fig:blocks}
\end{figure}
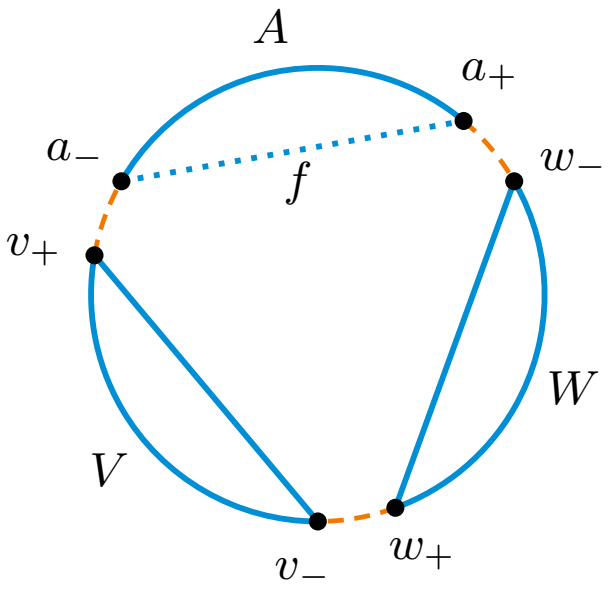

By the note after Lemma \ref{lem:reconnect}, there are a vertex $r_1$ with $r_1c_1\in E(K_A)\setminus E(D)$ and a vertex $r_2$ with $r_2c_2\in E(K_V)\setminus E(D)$. We orient $K_W$ as follows. If $r_1c_1=f$, any orientation will do. Otherwise $r_1$ and $c_1$ are consecutive in $A$. If $c_1$ comes after $r_1$ in $A$, we orient $K_W$ forward, that is, the successor of each vertex of $W$ is the next vertex of $W$, and the successor of $w_+$ is $w_-$. If $c_1$ comes before $r_1$ in $A$, we orient $K_W$ backward, that is, the successor of each vertex of $W$ is the previous vertex of $W$, and the successor of $w_-$ is $w_+$.

We apply Lemma \ref{lem:reconnect} with $K_1=K_A$ and $K_2=K_V$. Let $T'$ be the 2-factor of $G+f$ that it gives. By (i) of that lemma, at most three edges of $T'$ are not edges of $T$, and $T$ has three edges outside $C$. So
\begin{equation}\label{eq:six}
\text{$T'$ has at most six edges outside $C$, and at most five if $f$ is not an edge of $T'$.}
\end{equation}
By (ii) of that lemma and (S2),
\begin{equation}\label{eq:gain}
|E(T')\cap E(D)|\ge |E(C)\cap E(D)|+2.
\end{equation}
By (iii) of that lemma, there are three cases.

\case{2.1} $T'$ has two components, a cycle $K$ with vertex set $V(A)\cup V(V)$ and the cycle $K_W$. We choose an edge $e$ of $K$ at $a_+$. If $f$ is an edge of $K$, let $e=f$. Otherwise let $e$ be an edge of $K$ at $a_+$ that is outside $C$. There is one, because one of the two edges of $C$ at $a_+$ is $a_+w_-$, which is not an edge of $K$. In both cases $e$ is outside $C$, and $K-e$ is a path of $G$. Let $A'$ be this path, written with $\last(A')=a_+$, and let
\[
Q=A'W.
\]
This is a Hamiltonian path of $G$ with the junction $a_+w_-$, which is an edge of $C$. The edges of $Q$ outside $C$ are the edges of $K$ outside $C$ other than $e$. By \eqref{eq:six}, and since $w_-w_+$ is an edge of $K_W$ outside $C$, the cycle $K$ has at most five edges outside $C$. Thus $d(Q,C)\le 4$. By Lemma \ref{lem:excess}, $\dist(P,Q)\le 140$.

We apply Lemma \ref{lem:completion} to $Q=A'W$, where $W$ is a closable path of the cycle $K_W$ of $G$. The endpoints of $A'$ are the two vertices of $e$, so the 2-factor in that lemma is $T'$. We obtain a Hamiltonian cycle $H$ of $G$ with $|E(H)\cap E(D)|\ge |E(T')\cap E(D)|-1$ and a closable path $H'$ of $H$ with $\dist(Q,H')\le 34$. By \eqref{eq:gain}, $H$ has more edges of $D$ than $C$ has. We take $C'=H$ and $P'=H'$. Then $\dist(P,P')\le 174$. End of Case 2.1.

In the remaining two cases (iii)(b) of Lemma \ref{lem:reconnect} holds with $K_3=K_W$. Then $T'$ is a Hamiltonian cycle of $G+f$, and we write $J=T'$.

\case{2.2} $f$ is not an edge of $J$. Then $J$ is a Hamiltonian cycle of $G$. By \eqref{eq:six} it has at most five edges outside $C$. By \eqref{eq:gain} it is not $C$, so it has an edge $e$ outside $C$. Let $P'$ be the path $J-e$. Then $d(P',C)\le 4$. By Lemma \ref{lem:excess}, $\dist(P,P')\le 140$. We take $C'=J$. End of Case 2.2.

\case{2.3} $f$ is an edge of $J$. Let $Q$ be the path $J-f$, written with $\first(Q)=a_-$ and $\last(Q)=a_+$. It is a Hamiltonian path of $G$, and $d(Q,C)\le 5$ by \eqref{eq:six}. We show the following.
\begin{enumerate}[label=(\roman*),nosep]
\item Let $\omega$ be a vertex of $W$, and let $\omega'$ be the vertex after $\omega$ in $Q$. Then $\omega'$ is not the vertex after $\omega$ in $W$.
\item There is a Hamiltonian path $R$ of $G$ with $d(R,C)\le 4$ and $\dist(Q,R)\le 1$.
\end{enumerate}

Proof of (i). Let $X_1$, $X_2$, $X_3$, $x$ and $y$ be as in Lemma \ref{lem:reconnect}(iii)(b). So $X_1$ is the path $K_A-r_1c_1$ from $c_1$ to $r_1$, $X_2$ is the path $K_V-r_2c_2$ from $c_2$ to $r_2$, $X_3$ is the path $K_W-xy$ from $x$ to $y$, and $X_1X_3X_2\rv$ is a closable path of $J$. Since $f$ is an edge of $J$, we have $r_1c_1\ne f$. So $r_1$ and $c_1$ are consecutive in $A$. Recall that $y$ is the successor of $x$ in the orientation of $K_W$. So in $X_3$ every vertex other than $y$ is followed by its predecessor in that orientation.

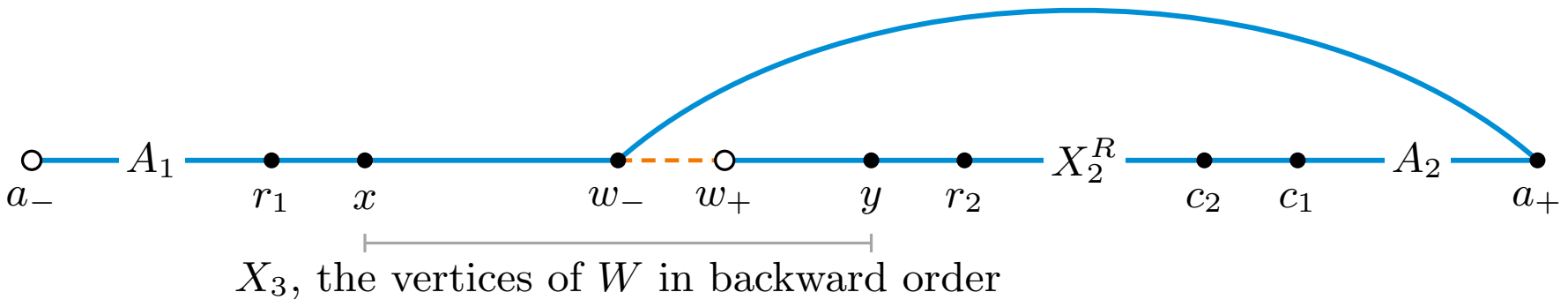
\begin{figure}[ht]
\centering
\begin{tikzpicture}[x=1cm,y=1cm]
\seg{0}{1.8}{0}{$A_1$}
\draw[hp] (1.8,0) -- (2.5,0);
\draw[hp] (2.5,0) -- (4.4,0);
\draw[removed] (4.4,0) -- (5.2,0);
\draw[hp] (5.2,0) -- (6.3,0);
\draw[hp] (6.3,0) -- (7.0,0);
\seg{7.0}{8.8}{0}{$X_2\rv$}
\draw[hp] (8.8,0) -- (9.5,0);
\seg{9.5}{11.3}{0}{$A_2$}
\draw[hp] (11.3,0) .. controls (9.6,1.5) and (6.1,1.5) .. (4.4,0);
\node[endp] at (0,0) {}; \node[vtx] at (1.8,0) {}; \node[vtx] at (2.5,0) {}; \node[vtx] at (4.4,0) {}; \node[endp] at (5.2,0) {}; \node[vtx] at (6.3,0) {}; \node[vtx] at (7.0,0) {}; \node[vtx] at (8.8,0) {}; \node[vtx] at (9.5,0) {}; \node[vtx] at (11.3,0) {};
\node[lab] at (0,-0.3) {$a_-$}; \node[lab] at (1.8,-0.3) {$r_1$}; \node[lab] at (2.5,-0.3) {$x$}; \node[lab] at (4.4,-0.3) {$w_-$}; \node[lab] at (5.2,-0.3) {$w_+$}; \node[lab] at (6.3,-0.3) {$y$}; \node[lab] at (7.0,-0.3) {$r_2$}; \node[lab] at (8.8,-0.3) {$c_2$}; \node[lab] at (9.5,-0.3) {$c_1$}; \node[lab] at (11.3,-0.3) {$a_+$};

\draw[other] (2.5,-0.62) -- (6.3,-0.62); \draw[other] (2.5,-0.55) -- (2.5,-0.69); \draw[other] (6.3,-0.55) -- (6.3,-0.69);
\node[lab] at (4.4,-0.9) {$X_3$, the vertices of $W$ in backward order};
\end{tikzpicture}
\caption{Case 2.3 in the proof of Proposition \ref{prop:stage}, when $c_1$ comes after $r_1$ in $A$ and $\omega'=w_+$. The path $Q$ runs from $a_-$ to $a_+$. The backbite $\bb{a_+}{w_-}$ adds the edge $a_+w_-$ of $C$ and removes the edge $w_-w_+$, which is outside $C$. The path $R$ is drawn, with endpoints $a_-$ and $w_+$.}\label{fig:backward}
\end{figure}

Assume first that $c_1$ comes after $r_1$ in $A$. Then $X_1$ runs from $c_1$ along $A$ to $a_+$, then along $f$ to $a_-$, and then along $A$ to $r_1$. Let $A_1$ be the part of $A$ from $a_-$ to $r_1$ and let $A_2$ be the part of $A$ from $c_1$ to $a_+$. Then
\[
Q=A_1\,X_3\,X_2\rv\,A_2.
\]
In this case $K_W$ is oriented forward. So in $X_3$ every vertex other than $y$ is followed by the previous vertex of $W$, where the previous vertex of $w_-$ is $w_+$. The vertex $y$ is followed in $Q$ by $r_2$, which is not a vertex of $W$. Since $W$ has at least three vertices, (i) holds. See Figure \ref{fig:backward}.

Assume now that $c_1$ comes before $r_1$ in $A$. Then $X_1$ runs from $c_1$ back along $A$ to $a_-$, then along $f$ to $a_+$, and then back along $A$ to $r_1$. Let $A_1$ be the part of $A$ from $a_-$ to $c_1$ and let $A_2$ be the part of $A$ from $r_1$ to $a_+$. Then
\[
Q=A_1\,X_2\,X_3\rv\,A_2.
\]
In this case $K_W$ is oriented backward. So in $X_3$ every vertex other than $y$ is followed by the next vertex of $W$, where the next vertex of $w_+$ is $w_-$. Thus in $X_3\rv$ every vertex other than $x$ is followed by the previous vertex of $W$, where the previous vertex of $w_-$ is $w_+$. The vertex $x$ is followed in $Q$ by $r_1$, which is not a vertex of $W$. So (i) holds. End of proof for (i).

Proof of (ii). Let $\omega'$ be the vertex after $w_-$ in $Q$. The two neighbours of $w_-$ in $C$ are $a_+$ and the vertex after $w_-$ in $W$. By (i), $\omega'$ is not the second of these.

Assume that $\omega'\ne a_+$. Then $w_-\omega'$ is an edge of $Q$ outside $C$. Since $a_+\sim w_-$ and $w_-$ is not next to $a_+$ in $Q$, there is a backbite $\bb{a_+}{w_-}$ on $Q$. It adds the edge $a_+w_-$ of $C$ and removes $w_-\omega'$. Let $R$ be its result. Then $d(R,C)\le d(Q,C)-1\le 4$.

Assume that $\omega'=a_+$. Then $a_+w_-$ is an edge of $J$. It is an edge of $C$ and it is not an edge of $T$. So at most two of the edges of $J$ that are not edges of $T$ are outside $C$. Then $J$ has at most five edges outside $C$, and $d(Q,C)\le 4$. We take $R=Q$. End of proof for (ii).

By (ii) and Lemma \ref{lem:excess}, $\dist(P,R)\le 140$, and so $\dist(P,Q)\le 141$. If $a_-\sim a_+$, then $Q$ is a closable path of $J$, and $J$ is a Hamiltonian cycle of $G$. We take $C'=J$ and $P'=Q$, and \eqref{eq:gain} shows that $C'$ has more edges of $D$ than $C$ has. Assume that $a_-$ and $a_+$ are not adjacent. By Lemma \ref{lem:closing}, a backbite on $Q$ results in a closable path $P'$. Let $C'$ be the Hamiltonian cycle of $G$ formed by $P'$ and its closing edge. A backbite removes one edge, so $C'$ has all the edges of $Q$ but one. The pair $f$ is not an edge of $D$, so every edge of $J$ that is an edge of $D$ is an edge of $Q$. Thus $|E(C')\cap E(D)|\ge |E(J)\cap E(D)|-1$, and by \eqref{eq:gain} $C'$ has more edges of $D$ than $C$ has. In both cases $\dist(P,P')\le 142$. End of Case 2.3.
\end{proof}

\section{Paths that follow cycles}\label{sec:cyclic}

There remain Lemmas \ref{lem:excess}, \ref{lem:merger} and \ref{lem:completion}. All three rest on Lemma \ref{lem:cyclic} below, so we prove it first. It concerns Hamiltonian paths that consist of closable paths of cycles, possibly after an initial path, and it bounds the number of backbites needed to change these closable paths. Its proof uses Lemma \ref{lem:rotate} and the following lemma.

\begin{lemma}\label{lem:flip}
Let $K$ be a Hamiltonian cycle of $G$, and let $E$ and $E'$ be the two closable paths of $K$ with the same first vertex. Then the backbite at $\last(E)$ that adds the closing edge of $E$ takes $E$ to $E'$.
\end{lemma}

\begin{proof}
Let $E=(x_1,\dots,x_r)$. Then $r\ge 3$, $x_r$ and $x_1$ are adjacent, and $E'=(x_1,x_r,\dots,x_2)$. The backbite $\bb{x_r}{x_1}$ on $E$ removes $x_1x_2$ and results in $(x_2,\dots,x_r,x_1)$, which is $E'$ reversed.
\end{proof}

\begin{lemma}\label{lem:cyclic}
Let $G$ be an Ore graph.
\begin{enumerate}[label=(\roman*),nosep]
\item Let $K$ be a cycle of $G$ and let $H$ be a nonempty path of $G$ with $V(H)=V(G)\setminus V(K)$. Let $E$ and $E'$ be closable paths of $K$ such that $HE$ and $H\rv E'$ are Hamiltonian paths of $G$. Then $\dist(HE,H\rv E')\le 3$.
\item Let $K$ and $H$ be as in (i). Let $E$ and $E'$ be closable paths of $K$ such that $HE$ and $HE'$ are Hamiltonian paths of $G$. Then $\dist(HE,HE')\le 8$.
\item Let $U$ and $W$ be vertex-disjoint cycles of $G$ with $V(U)\cup V(W)=V(G)$. Then any two Hamiltonian paths of $G$ that are concatenations of closable paths of $U$ and $W$ are at distance at most $32$.
\end{enumerate}
\end{lemma}

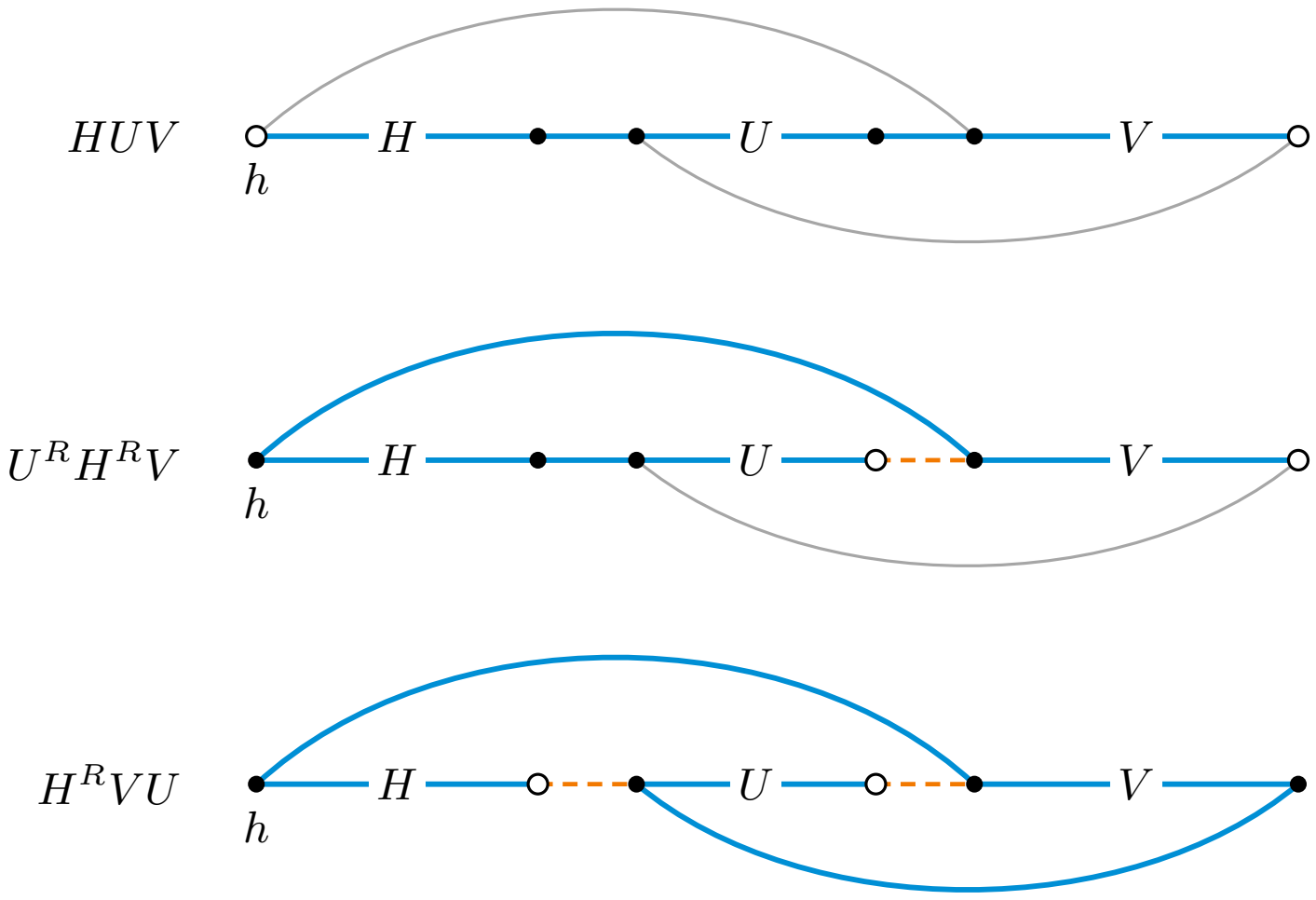
\begin{figure}[ht]
\centering
\begin{tikzpicture}[x=1cm,y=1cm]
\node[lab,anchor=east] at (-0.4,0) {$HUV$};
\seg{0}{2.0}{0}{$H$} \draw[hp] (2.0,0)--(2.7,0); \seg{2.7}{4.4}{0}{$U$} \draw[hp] (4.4,0)--(5.1,0); \seg{5.1}{7.4}{0}{$V$}
\draw[other] (0,0) .. controls (1.3,1.2) and (3.8,1.2) .. (5.1,0);
\draw[other] (2.7,0) .. controls (3.9,-1.0) and (6.2,-1.0) .. (7.4,0);
\node[endp] at (0,0) {}; \node[vtx] at (2.0,0) {}; \node[vtx] at (2.7,0) {}; \node[vtx] at (4.4,0) {}; \node[vtx] at (5.1,0) {}; \node[endp] at (7.4,0) {};
\node[lab] at (0,-0.3) {$h$};
\begin{scope}[yshift=-2.3cm]
\node[lab,anchor=east] at (-0.4,0) {$U\rv H\rv V$};
\seg{0}{2.0}{0}{$H$} \draw[hp] (2.0,0)--(2.7,0); \seg{2.7}{4.4}{0}{$U$} \draw[removed] (4.4,0)--(5.1,0); \seg{5.1}{7.4}{0}{$V$}
\draw[hp] (0,0) .. controls (1.3,1.2) and (3.8,1.2) .. (5.1,0);
\draw[other] (2.7,0) .. controls (3.9,-1.0) and (6.2,-1.0) .. (7.4,0);
\node[vtx] at (0,0) {}; \node[vtx] at (2.0,0) {}; \node[vtx] at (2.7,0) {}; \node[endp] at (4.4,0) {}; \node[vtx] at (5.1,0) {}; \node[endp] at (7.4,0) {};
\node[lab] at (0,-0.3) {$h$};
\end{scope}
\begin{scope}[yshift=-4.6cm]
\node[lab,anchor=east] at (-0.4,0) {$H\rv VU$};
\seg{0}{2.0}{0}{$H$} \draw[removed] (2.0,0)--(2.7,0); \seg{2.7}{4.4}{0}{$U$} \draw[removed] (4.4,0)--(5.1,0); \seg{5.1}{7.4}{0}{$V$}
\draw[hp] (0,0) .. controls (1.3,1.2) and (3.8,1.2) .. (5.1,0);
\draw[hp] (2.7,0) .. controls (3.9,-1.0) and (6.2,-1.0) .. (7.4,0);
\node[vtx] at (0,0) {}; \node[endp] at (2.0,0) {}; \node[vtx] at (2.7,0) {}; \node[endp] at (4.4,0) {}; \node[vtx] at (5.1,0) {}; \node[vtx] at (7.4,0) {};
\node[lab] at (0,-0.3) {$h$};
\end{scope}
\end{tikzpicture}
\caption{The two backbites that give \eqref{eq:transfer} when $U$ is not empty. The first adds the edge from $h$ to the first vertex of $V$. The second adds the closing edge of the closable path $UV$.}\label{fig:transfer}
\end{figure}

\begin{proof}
Proof of (i). Let $h=\first(H)$. Since $H\rv E'$ is a path, $h\sim\first(E')$. Write $E=UV$, where $\first(V)=\first(E')$ and $U$ may be empty. First we show that
\begin{equation}\label{eq:transfer}
\dist(HE,\,H\rv VU)\le 2.
\end{equation}
Assume that $U$ is empty. If $|H|\ge 2$, the backbite $\bb{h}{\first(V)}$ on $HV$ results in $H\rv V$. If $|H|=1$, then $H\rv V=HV$. Assume that $U$ is not empty. The backbite $\bb{h}{\first(V)}$ on $HUV$ results in $U\rv H\rv V$. This is the same Hamiltonian path as $V\rv HU$. Since $UV$ is a closable path of $K$, the vertices $\last(V)$ and $\first(U)$ are adjacent. The backbite $\bb{\last(V)}{\first(U)}$ on $V\rv HU$ results in $H\rv VU$. So \eqref{eq:transfer} holds. See Figure \ref{fig:transfer}.

The sequences $VU$ and $E'$ are closable paths of $K$ with the same first vertex. If $E'=VU$, we are done. Otherwise, by Lemma \ref{lem:flip} applied to the graph $G[V(K)]$, a backbite at the last vertex of $H\rv VU$ that adds the closing edge of $VU$ results in $H\rv E'$. Thus $\dist(HE,H\rv E')\le 3$. End of proof for (i).

Proof of (ii). Let $s=\first(H)$.

\case{1} $s$ has a neighbour $w$ in $K$. Let $E''$ be a closable path of $K$ with $\first(E'')=w$. Then $H\rv E''$ is a Hamiltonian path of $G$. By (i), $\dist(HE,H\rv E'')\le 3$ and $\dist(HE',H\rv E'')\le 3$. Thus $\dist(HE,HE')\le 6$. End of Case 1.

\case{2} $s$ has no neighbour in $K$. Let $r=\first(E')$. Then $s$ and $r$ are not adjacent, so $\deg(s)+\deg(r)\ge n$. Let $(y_1,\dots,y_n)$ be the ordering of the vertices of $G$ that begins with $H$, continues with the vertices of $K$ other than $r$ in any order, and ends with $r$. We apply Observation \ref{lem:crossing} with $c=s$ and $c'=r$. Since $y_1=s$ and $y_n=r$, statements (i) and (ii) of that observation do not hold. So there is an index $i$ with $s\sim y_{i+1}$ and $r\sim y_i$. Since $s$ has no neighbour in $K$, the vertex $y_{i+1}$ is a vertex of $H$, and then so is $y_i$. Since $r$ and $s$ are not adjacent, $i\ne 1$. Write $H=H_1H_2$ with $\last(H_1)=y_i$ and $\first(H_2)=y_{i+1}$. Then $|H_1|\ge 2$, and the backbite $\bb{s}{y_{i+1}}$ takes $HE$ to $H_1\rv H_2E$ and takes $HE'$ to $H_1\rv H_2E'$. The first vertex $y_i$ of the path $H_1\rv H_2$ has the neighbour $r$ in $K$. By Case 1 applied to $H_1\rv H_2$, we have $\dist(H_1\rv H_2E,H_1\rv H_2E')\le 6$. Thus $\dist(HE,HE')\le 8$. End of Case 2. End of proof for (ii).

Proof of (iii). First we choose the names $U$ and $W$ so that every vertex of $U$ has a neighbour in $W$. This is possible. Indeed, let $u$ be a vertex of $U$ with no neighbour in $W$ and let $w$ be a vertex of $W$ with no neighbour in $U$. Then $u$ and $w$ are not adjacent, $\deg(u)\le |V(U)|-1$ and $\deg(w)\le |V(W)|-1$. This gives $\deg(u)+\deg(w)\le n-2$, which is not possible in an Ore graph. So one of the two cycles has no such vertex.

We need two facts.
\begin{enumerate}[label=(\alph*),nosep]
\item Let $X$ be a Hamiltonian path of $G[V(U)]$ and let $E$ be a closable path of $W$ such that $XE$ is a Hamiltonian path of $G$. Let $X'$ be the result of one backbite on $X$ in $G[V(U)]$. Then there are a closable path $E'$ of $W$ and a sequence $X''$, which is $X'$ or $(X')\rv$, such that $X''E'$ is a Hamiltonian path of $G$ with $\dist(XE,X''E')\le 4$.
\item Let $X$ and $Y$ be closable paths of $U$, let $x$ be an endpoint of $X$ and let $z$ be an endpoint of $Y$. Assume that $x=z$, or $x\sim z$, or $x$ and $z$ have a common neighbour in $U$. Then $\dist_{G[V(U)]}(X,Y)\le 5$.
\end{enumerate}

Proof of (a). Assume that the backbite is at $\first(X)$. Then the same backbite takes $XE$ to $X'E$, where $X'$ is written with $\last(X')=\last(X)$. Assume that the backbite is at $\last(X)$. The vertex $\first(X)$ has a neighbour $w$ in $W$. Let $E'$ be a closable path of $W$ with $\first(E')=w$. Then $X\rv E'$ is a Hamiltonian path of $G$, and $\dist(XE,X\rv E')\le 3$ by (i). The backbite is now at the first vertex of $X\rv$, so it takes $X\rv E'$ to $X''E'$, where $X''$ is $X'$ or $(X')\rv$. End of proof for (a).

Proof of (b). Reversing $X$ and $Y$ if necessary, we may assume that $\first(X)=x$ and $\first(Y)=z$. Let $Y_0$ be the closable path of $U$ with first vertex $z$ that runs around $U$ in the same direction as $X$. So if $X=AB$ with $\first(B)=z$, then $Y_0=BA$, and if $z=x$, then $Y_0=X$. As in the proof of Lemma \ref{lem:samecycle}, Lemma \ref{lem:rotate} applied to the graph $G[V(U)]$ gives $\dist_{G[V(U)]}(X,Y_0)\le 4$. Here the common neighbour is taken in $U$. The closable paths $Y_0$ and $Y$ have the same first vertex. By Lemma \ref{lem:flip} applied to the graph $G[V(U)]$, they are at distance at most $1$ in $R(G[V(U)])$. End of proof for (b).

Now let $XE$ and $YE^*$ be two Hamiltonian paths of $G$, where $X$ and $Y$ are closable paths of $U$ and $E$ and $E^*$ are closable paths of $W$. Let $x=\last(X)$ and $z=\last(Y)$. By Observation \ref{obs:common}, we have $x=z$, or $x\sim z$, or $x$ and $z$ have a common neighbour.

\case{1} $x=z$, or $x\sim z$, or $x$ and $z$ have a common neighbour in $U$. By (b), at most five backbites in $G[V(U)]$ take $X$ to $Y$. We apply (a) to each of them in turn, starting from $XE$. This gives a Hamiltonian path $Y''E''$ of $G$, where $Y''$ is $Y$ or $Y\rv$ and $E''$ is a closable path of $W$, with $\dist(XE,Y''E'')\le 20$. If $Y''=Y\rv$, its first vertex $z$ has a neighbour in $W$, so there is a closable path $E'''$ of $W$ such that $YE'''$ is a Hamiltonian path of $G$, and $\dist(Y\rv E'',YE''')\le 3$ by (i). If $Y''=Y$, let $E'''=E''$. By (ii), $\dist(YE''',YE^*)\le 8$. Thus $\dist(XE,YE^*)\le 20+3+8=31$. End of Case 1.

\case{2} Case 1 does not hold. Then $x$ and $z$ are distinct and not adjacent, and by Observation \ref{obs:common} they have a common neighbour $w$, which is a vertex of $W$. Let $N$ be a closable path of $W$ with $\first(N)=w$. Then $XN$ and $YN$ are Hamiltonian paths of $G$. By (ii), $\dist(XE,XN)\le 8$ and $\dist(YN,YE^*)\le 8$. The paths $XN$ and $YN$ are the same Hamiltonian paths as $N\rv X\rv$ and $N\rv Y\rv$. Here $N\rv$ is a path on the vertices outside $U$, and $X\rv$ and $Y\rv$ are closable paths of $U$. By (ii) with $U$ in the role of $K$, $\dist(N\rv X\rv,N\rv Y\rv)\le 8$. Thus $\dist(XE,YE^*)\le 24$. End of Case 2. End of proof for (iii).
\end{proof}

\section{Merger and completion}\label{sec:merger}

In this section we prove Lemmas \ref{lem:merger} and \ref{lem:completion}.

\begin{figure}[ht]
\centering
\begin{tikzpicture}[x=1cm,y=1cm]
\node[lab,anchor=east] at (-0.4,0) {$ABS$};
\seg{0}{2.2}{0}{$A$} \draw[hp] (2.2,0)--(3.0,0); \seg{3.0}{5.2}{0}{$B$} \draw[hp] (5.2,0)--(6.0,0); \seg{6.0}{8.6}{0}{$S$}
\draw[other] (0,0) .. controls (0.8,0.8) and (2.2,0.8) .. (3.0,0);
\draw[other] (2.2,0) .. controls (3.0,-0.8) and (4.4,-0.8) .. (5.2,0);
\node[endp] at (0,0) {}; \node[vtx] at (2.2,0) {}; \node[vtx] at (3.0,0) {}; \node[vtx] at (5.2,0) {}; \node[vtx] at (6.0,0) {}; \node[endp] at (8.6,0) {};
\node[lab] at (0,-0.3) {$a$}; \node[lab] at (2.05,-0.3) {$a'$}; \node[lab] at (3.0,0.3) {$b$}; \node[lab] at (5.2,0.3) {$b'$};
\begin{scope}[yshift=-2.0cm]
\node[lab,anchor=east] at (-0.4,0) {$A\rv BS$};
\seg{0}{2.2}{0}{$A$} \draw[removed] (2.2,0)--(3.0,0); \seg{3.0}{5.2}{0}{$B$} \draw[hp] (5.2,0)--(6.0,0); \seg{6.0}{8.6}{0}{$S$}
\draw[hp] (0,0) .. controls (0.8,0.8) and (2.2,0.8) .. (3.0,0);
\draw[other] (2.2,0) .. controls (3.0,-0.8) and (4.4,-0.8) .. (5.2,0);
\node[vtx] at (0,0) {}; \node[endp] at (2.2,0) {}; \node[vtx] at (3.0,0) {}; \node[vtx] at (5.2,0) {}; \node[vtx] at (6.0,0) {}; \node[endp] at (8.6,0) {};
\node[lab] at (0,-0.3) {$a$}; \node[lab] at (2.05,-0.3) {$a'$}; \node[lab] at (3.0,0.3) {$b$}; \node[lab] at (5.2,0.3) {$b'$};
\end{scope}
\end{tikzpicture}
\caption{Case 2 in the proof of Lemma \ref{lem:merger}. The edges $ab$ and $a'b'$ are edges of $U$, and $a'b$ is not. The backbite $\bb{a}{b}$ removes $a'b$, and $A\rv B$ is a closable path of $U$ with closing edge $a'b'$.}\label{fig:merger}
\end{figure}
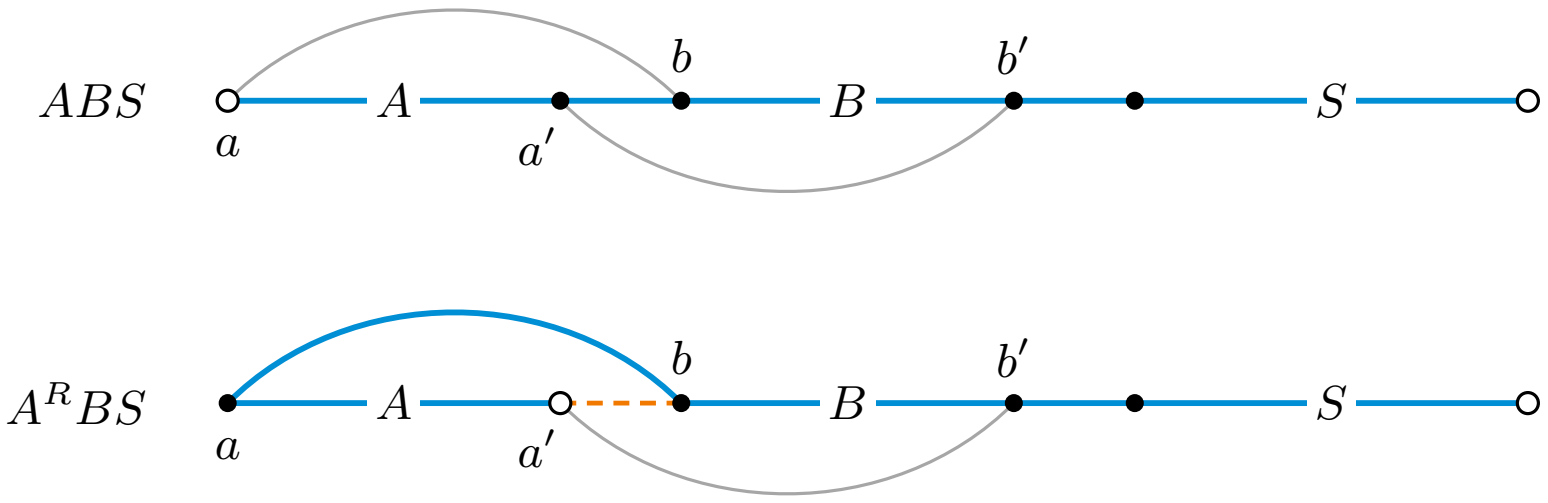

\begin{proof}[Proof of Lemma \ref{lem:merger}]
The cycle $H$ has an even and positive number of edges between $V(U)$ and $V(W)$. None of them is an edge of $T$, and $d(H,T)=d(T,H)\le 3$. So $H$ has exactly two such edges, $e_1$ and $e_2$. Let $Z_0$ be the path $H-e_1$, read so that $\first(Z_0)\in V(U)$. Its only edge between $V(U)$ and $V(W)$ is $e_2$. So $Z_0=XS$, where $X$ is a Hamiltonian path of $G[V(U)]$ and $S$ is a Hamiltonian path of $G[V(W)]$. We take $H'=Z_0$.

\case{1} $d(T,H)=2$. Then every edge of $X$ is an edge of $U$ and every edge of $S$ is an edge of $W$. So $X$ is a closable path of $U$ and $S$ is a closable path of $W$. By Lemma \ref{lem:cyclic}(iii), $\dist(Z,Z_0)\le 32$. End of Case 1.

\case{2} $d(T,H)=3$. Then $H$ has exactly one more edge $g$ that is not an edge of $T$, and both vertices of $g$ are in $V(U)$ or both are in $V(W)$. The assumptions are symmetric in $U$ and $W$, and $Z_0$ is the same Hamiltonian path as $S\rv X\rv$. So we may assume that both vertices of $g$ are in $V(U)$. Then $S$ is a closable path of $W$, and $g$ is the only edge of $X$ that is not an edge of $U$. Write
\[
X=AB,\qquad A=(a,\dots,a'),\qquad B=(b,\dots,b'),
\]
where $g=a'b$. The sequences $A$ and $B$ are the two paths that remain when two edges are removed from $U$. Each of these two edges joins an endpoint of $A$ to an endpoint of $B$, and neither of them is $a'b$. So they are $ab$ and $a'b'$. Since $ab$ is an edge of $U$ and $a'b$ is not, we have $a\ne a'$. So $|A|\ge 2$, and there is a backbite $\bb{a}{b}$ on $Z_0=ABS$. It removes $a'b$ and results in $A\rv BS$. See Figure \ref{fig:merger}. Since $a'b'$ is an edge of $U$, the sequence $A\rv B$ is a closable path of $U$. So $A\rv BS$ is a concatenation of closable paths of $U$ and $W$. By Lemma \ref{lem:cyclic}(iii), $\dist(Z,A\rv BS)\le 32$. Thus $\dist(Z,Z_0)\le 33$. End of Case 2.
\end{proof}

\begin{proof}[Proof of Lemma \ref{lem:completion}]
Let $K_A$ be the cycle $A+az$ of $G+az$.

\case{1} $a\sim z$. Then $T$ is a 2-factor of $G$ with the two components $K_A$ and $K_S$, and $AS$ is a concatenation of closable paths of $K_A$ and $K_S$. Let $c_1c_2$ be an edge of $D$ with $c_1\in V(K_A)$ and $c_2\in V(K_S)$. By Lemma \ref{lem:reconnect} applied to $T$, there is a Hamiltonian cycle $H$ of $G$ with $d(T,H)\le 3$ and $|E(H)\cap E(D)|\ge |E(T)\cap E(D)|$. By Lemma \ref{lem:merger}, there is a closable path $H'$ of $H$ with $\dist(AS,H')\le 33$. End of Case 1.

\case{2} $a$ and $z$ are not adjacent. Then $\deg(a)+\deg(z)\ge n$. We apply Lemma \ref{lem:repair} to $T$, with $K_A$ oriented from $a$ along $A$ to $z$ and back to $a$. It gives an edge $pq$ of $T$, where $q$ is the successor of $p$, such that $z\sim p$, $a\sim q$, the vertices $a$, $z$, $p$, $q$ are distinct, and $T_0=(T-\{az,pq\})+\{aq,zp\}$ is a 2-factor of $G$. Since $az$ is not an edge of $D$,
\begin{equation}\label{eq:lose}
|E(T_0)\cap E(D)|\ge |E(T)\cap E(D)|-1.
\end{equation}

\case{2.1} $pq$ is an edge of $K_S$. Then $T_0$ is a Hamiltonian cycle of $G$, and we take $H=T_0$. Let $E$ be the path $K_S-pq$, read from $p$ to $q$. Then $AE$ is a Hamiltonian path of $G$ with the junction $zp$, and it is a closable path of $H$ with the closing edge $qa$. By Lemma \ref{lem:cyclic}(ii), $\dist(AS,AE)\le 8$. We take $H'=AE$. End of Case 2.1.

\case{2.2} $pq$ is an edge of $K_A$. Then $p$ and $q$ are consecutive in $A$, and $p$ comes before $q$. Write $A=A_1A_2$ with $\last(A_1)=p$ and $\first(A_2)=q$. Since $p\ne a$, we have $|A_1|\ge 2$, and there is a backbite $\bb{a}{q}$ on $AS$. It results in $A_1\rv A_2S$. The path $A_1\rv A_2$ runs from $p$ to $z$, and $z\sim p$. So it is a closable path of the cycle $K'$ with the edge set $(E(A)\setminus\{pq\})\cup\{aq,zp\}$. The 2-factor $T_0$ has the two components $K'$ and $K_S$, and $A_1\rv A_2S$ is a concatenation of closable paths of $K'$ and $K_S$. As in Case 1, Lemma \ref{lem:reconnect} applied to $T_0$ gives a Hamiltonian cycle $H$ of $G$ with $d(T_0,H)\le 3$ and $|E(H)\cap E(D)|\ge |E(T_0)\cap E(D)|$, and Lemma \ref{lem:merger} gives a closable path $H'$ of $H$ with $\dist(A_1\rv A_2S,H')\le 33$. Thus $\dist(AS,H')\le 34$. End of Case 2.2.

In Cases 2.1 and 2.2, \eqref{eq:lose} gives $|E(H)\cap E(D)|\ge |E(T)\cap E(D)|-1$.
\end{proof}

\section{Paths close to a Hamiltonian cycle}\label{sec:excess}

There remains Lemma \ref{lem:excess}. It follows from Lemma \ref{lem:reduce} below, which lowers the number of edges outside $C$ by at least one. The proof of Lemma \ref{lem:reduce} needs a statement about two paths on the same set of vertices.

\begin{lemma}\label{lem:pathrepair}
Let $A$ be a path, and let $H$ be a path with $V(H)=V(A)$ and $d(H,A)=2$. Assume that both endpoints of $H$ are internal vertices of $A$ and that they are not adjacent in $A$. Let $F$ be the graph with the vertex set $V(A)$ and the edge set $E(A)\cup E(H)$. Then one of the following holds.
\begin{enumerate}[label=(\roman*),nosep]
\item There is a backbite on $H$ in $F$ that adds an edge of $A$ and results in a path $H_1$ with $d(H_1,A)\le 1$.
\item For each endpoint $u$ of $H$, with $u'$ the other endpoint of $H$, there are a backbite at $u$ on $H$ in $F$ that adds an edge of $A$ and results in a path $H_1$, and a backbite at $u'$ on $H_1$ in $F$ that adds an edge of $A$ and results in a path $H_2$ with $d(H_2,A)\le 1$.
\end{enumerate}
\end{lemma}

Note that a backbite that adds an edge of $A$ does not increase the number of edges outside $A$. So $d(H_1,A)\le 2$ in (ii).

\begin{figure}[ht]
\centering
\begin{tikzpicture}[x=1cm,y=1cm]
\begin{scope}
\node[lab,anchor=east] at (-0.3,0) {Case 1};
\seg{0}{1.6}{0}{$Y$} \draw[removed] (1.6,0)--(2.2,0); \seg{2.2}{4.6}{0}{$X$ or $X\rv$} \draw[hp] (4.6,0)--(5.2,0); \seg{5.2}{6.8}{0}{$Z\rv$}
\draw[hp] (1.6,0) .. controls (2.9,1.2) and (5.5,1.2) .. (6.8,0);
\node[endp] at (0,0) {}; \node[vtx] at (1.6,0) {}; \node[endp] at (2.2,0) {}; \node[vtx] at (4.6,0) {}; \node[vtx] at (5.2,0) {}; \node[vtx] at (6.8,0) {};
\node[lab] at (0,-0.3) {$y$}; \node[lab] at (1.6,-0.3) {$y'$}; \node[lab] at (5.2,-0.3) {$z'$}; \node[lab] at (6.8,-0.3) {$z$};
\end{scope}
\begin{scope}[yshift=-2.1cm]
\node[lab,anchor=east] at (-0.3,0) {Case 2.1};
\seg{0}{1.6}{0}{$X\rv$} \draw[removed] (1.6,0)--(2.2,0); \seg{2.2}{3.8}{0}{$Y$} \draw[hp] (3.8,0)--(4.4,0); \seg{4.4}{6.0}{0}{$Z\rv$}
\draw[hp] (0,0) .. controls (0.6,0.8) and (1.6,0.8) .. (2.2,0);
\node[vtx] at (0,0) {}; \node[endp] at (1.6,0) {}; \node[vtx] at (2.2,0) {}; \node[vtx] at (3.8,0) {}; \node[vtx] at (4.4,0) {}; \node[endp] at (6.0,0) {};
\node[lab] at (0,-0.3) {$x'$}; \node[lab] at (1.6,-0.3) {$x$}; \node[lab] at (2.2,-0.3) {$y$}; \node[lab] at (3.8,-0.3) {$y'$}; \node[lab] at (4.4,-0.3) {$z'$}; \node[lab] at (6.0,-0.3) {$z$};
\end{scope}
\begin{scope}[yshift=-4.4cm]
\node[lab,anchor=east] at (-0.3,0) {Case 2.2};
\seg{0}{1.6}{0}{$X\rv$} \draw[removed] (1.6,0)--(2.2,0); \seg{2.2}{3.3}{0}{$Y_1\rv$} \draw[removed] (3.3,0)--(3.8,0); \draw[hp] (3.8,0)--(4.4,0); \seg{4.4}{6.0}{0}{$Z\rv$}
\draw[hp] (0,0) .. controls (1.0,1.1) and (2.8,1.1) .. (3.8,0);
\draw[hp] (2.2,0) .. controls (3.2,-1.1) and (5.0,-1.1) .. (6.0,0);
\node[vtx] at (0,0) {}; \node[endp] at (1.6,0) {}; \node[vtx] at (2.2,0) {}; \node[endp] at (3.3,0) {}; \node[vtx] at (3.8,0) {}; \node[vtx] at (4.4,0) {}; \node[vtx] at (6.0,0) {};
\node[lab] at (0,-0.3) {$x'$}; \node[lab] at (1.6,0.3) {$x$}; \node[lab] at (2.2,0.3) {$y'$}; \node[lab] at (3.9,-0.3) {$y$}; \node[lab] at (4.5,0.3) {$z'$}; \node[lab] at (6.0,0.3) {$z$};
\end{scope}
\end{tikzpicture}
\caption{The proof of Lemma \ref{lem:pathrepair}. Each row shows $H$ after the backbites of that case. The curved edges are the edges of $A$ that are added, and the dashed edges are removed. In Case 2.2 the first backbite adds $x'y$ and removes an edge of $Y$, and the second adds $y'z$ and removes the junction $y'x$.}\label{fig:pathrepair}
\end{figure}
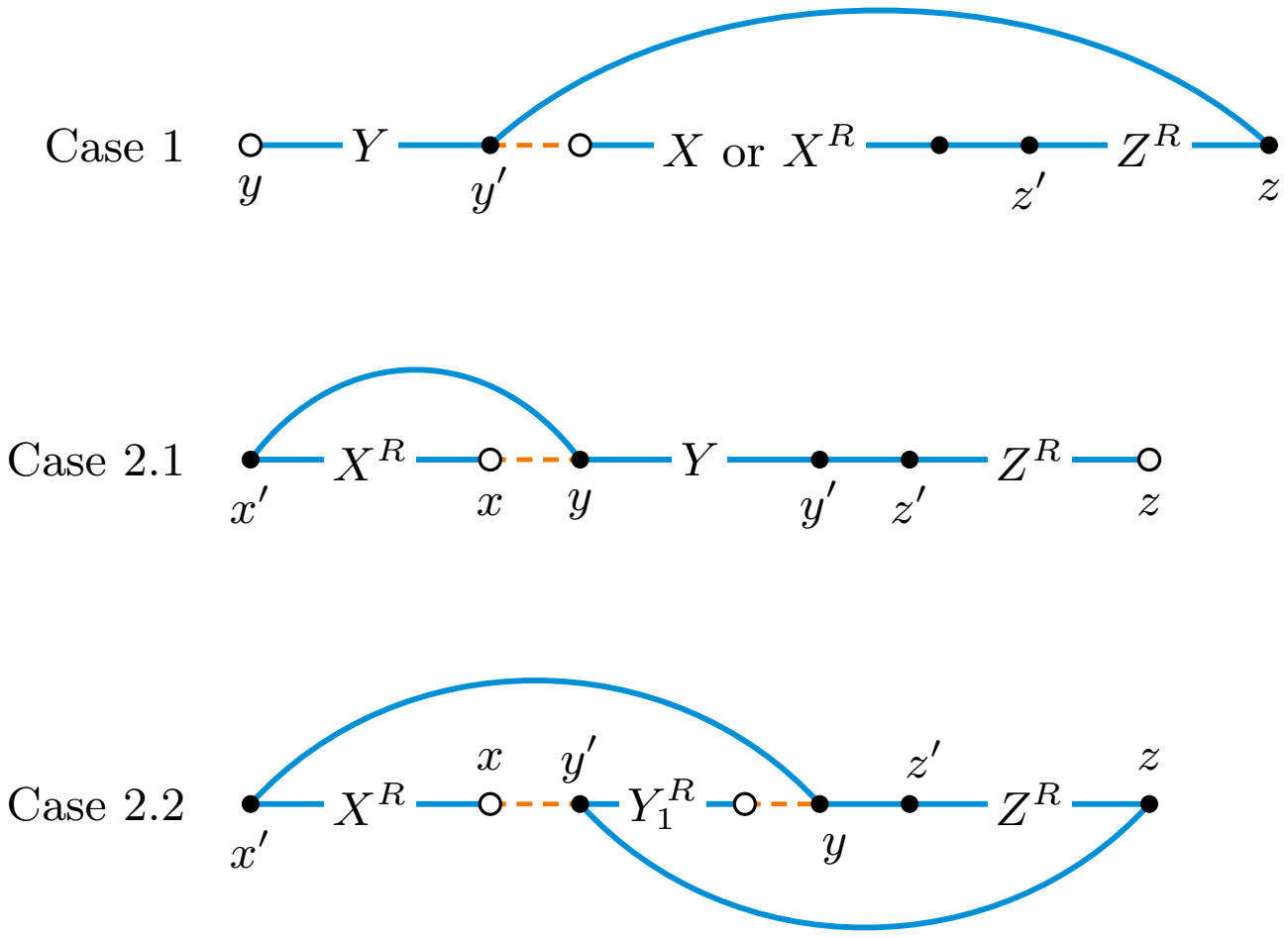

\begin{proof}
Since $d(A,H)=d(H,A)=2$, exactly two edges of $A$ are not edges of $H$. Removing them from $A$ leaves three paths $X$, $Y$ and $Z$ with $A=XYZ$. Let
\[
X=(x,\dots,x'),\qquad Y=(y,\dots,y'),\qquad Z=(z,\dots,z').
\]
The two removed edges are $x'y$ and $y'z$. The path $H$ consists of $X$, $Y$ and $Z$, each of them forward or reversed, and of two junctions, which are the two edges of $H$ outside $A$. The endpoints of $H$ are internal vertices of $A$, so neither of them is $x$ or $z'$. See Figure \ref{fig:pathrepair}.

\case{1} $Y$ is not the middle one of the three paths in $H$. Reversing $H$, and reversing $A$ if necessary, which exchanges the roles of $X$ and $Z$, we may assume that $H$ begins with $Y$ or $Y\rv$, continues with $X$ or $X\rv$, and ends with $Z$ or $Z\rv$. The last vertex of $H$ is $z$ or $z'$, and it is not $z'$. So $z\ne z'$ and $H$ ends with $Z\rv$. The first vertex of $H$ is $y$ or $y'$. It is not $y'$, because $y'$ and $z$ are adjacent in $A$. So $H$ begins with $Y$. Since $z\ne z'$, the vertex next to $z$ in $H$ is a vertex of $Z$. So there is a backbite $\bb{z}{y'}$ on $H$ in $F$. It adds the edge $y'z$ of $A$ and removes the junction at $y'$. Its result has one edge outside $A$. So (i) holds. End of Case 1.

\case{2} $Y$ is the middle one of the three paths in $H$. Reversing $H$ if necessary, we may assume that $H$ begins with $X$ or $X\rv$ and ends with $Z$ or $Z\rv$. The first vertex of $H$ is not $x$, so $x\ne x'$ and $H$ begins with $X\rv$. The last vertex of $H$ is not $z'$, so $z\ne z'$ and $H$ ends with $Z\rv$.

\case{2.1} $H=X\rv YZ\rv$. Since $|X|\ge 2$, there is a backbite $\bb{x'}{y}$ on $H$ in $F$. It adds the edge $x'y$ of $A$ and removes the junction $xy$. Its result is $XYZ\rv$, which has one edge outside $A$. So (i) holds. End of Case 2.1.

\case{2.2} $H=X\rv Y\rv Z\rv$ and $|Y|\ge 2$. We show that (ii) holds. Let $u=x'$. Write $Y=(y)Y_1$, so that $H=X\rv Y_1\rv(y)Z\rv$. The backbite $\bb{x'}{y}$ on $H$ adds the edge $x'y$ of $A$ and results in
\[
H_1=Y_1X(y)Z\rv.
\]
The last vertex of $Y_1$ is $y'$, and it is followed in $H_1$ by $x$. The backbite $\bb{z}{y'}$ on $H_1$ adds the edge $y'z$ of $A$ and removes the junction $y'x$. It results in
\[
H_2=X(y)Z\rv Y_1\rv,
\]
whose only edge outside $A$ is the junction $yz'$. Now let $u=z$. The assumptions of this case are symmetric under reversing $A$ and $H$, which exchanges $x'$ with $z$ and $y$ with $y'$. So there are also a backbite at $z$ on $H$ and then a backbite at $x'$ with the same properties. End of Case 2.2.
\end{proof}

\begin{lemma}\label{lem:reduce}
Let $G$ be an Ore graph and let $C$ be a Hamiltonian cycle of $G$. Let $Q$ be a Hamiltonian path of $G$ with $1\le d(Q,C)\le 4$. Then there is a Hamiltonian path $Q'$ of $G$ with $d(Q',C)<d(Q,C)$ and $\dist(Q,Q')\le 34$.
\end{lemma}

\begin{proof}
As before, an edge is outside $C$ if it is not an edge of $C$. Let $k=d(Q,C)$, the number of edges of $Q$ outside $C$. Let $t$ be an endpoint of $Q$. The vertex $t$ is in two edges of $C$ and in one edge of $Q$. Let $st$ be an edge of $C$ that is not an edge of $Q$. Write
\[
Q=HK_0,\qquad \first(K_0)=s,\qquad \last(K_0)=t,
\]
where $H$ may be empty. Since $st$ is not an edge of $Q$, the path $K_0$ has at least three vertices. Let $K$ be the cycle $K_0+st$ of $G$. Since $st$ is an edge of $C$, the edges of $K$ outside $C$ are the edges of $K_0$ outside $C$. See Figure \ref{fig:reduce}.

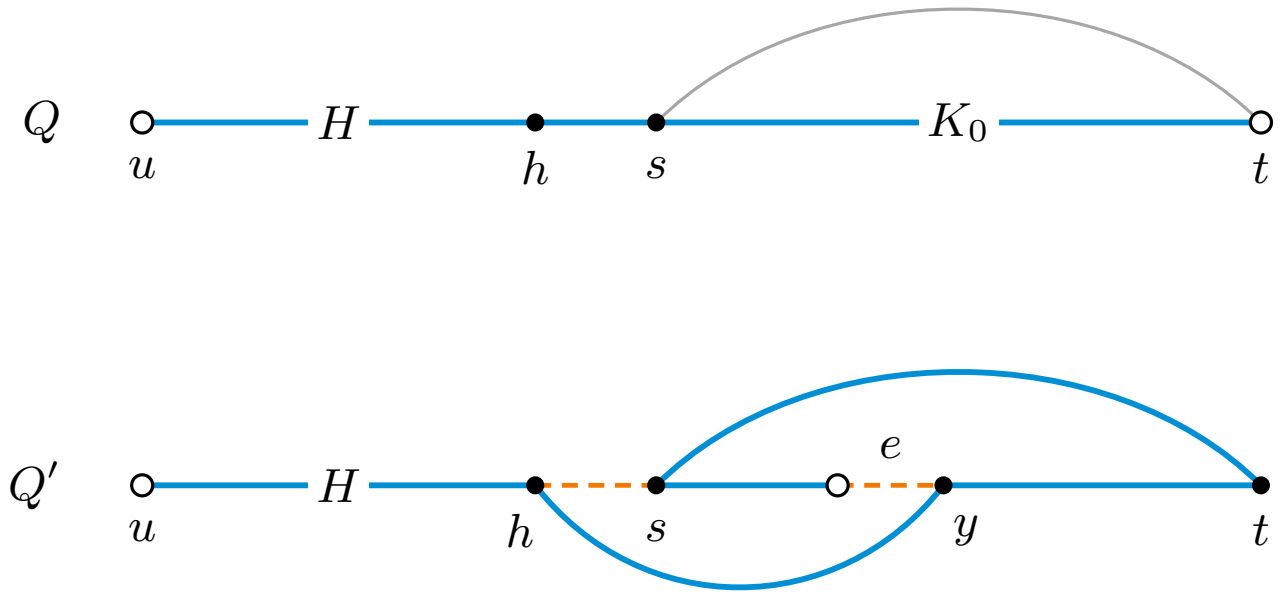
\begin{figure}[ht]
\centering
\begin{tikzpicture}[x=1cm,y=1cm]
\node[lab,anchor=east] at (-0.4,0) {$Q$};
\seg{0}{2.6}{0}{$H$} \draw[hp] (2.6,0)--(3.4,0); \seg{3.4}{7.4}{0}{$K_0$}
\draw[other] (3.4,0) .. controls (4.4,1.0) and (6.4,1.0) .. (7.4,0);
\node[endp] at (0,0) {}; \node[vtx] at (2.6,0) {}; \node[vtx] at (3.4,0) {}; \node[endp] at (7.4,0) {};
\node[lab] at (0,-0.3) {$u$}; \node[lab] at (2.6,-0.3) {$h$}; \node[lab] at (3.4,-0.3) {$s$}; \node[lab] at (7.4,-0.3) {$t$};
\begin{scope}[yshift=-2.4cm]
\node[lab,anchor=east] at (-0.4,0) {$Q'$};
\seg{0}{2.6}{0}{$H$} \draw[removed] (2.6,0)--(3.4,0); \draw[hp] (3.4,0)--(4.6,0); \draw[removed] (4.6,0)--(5.3,0); \draw[hp] (5.3,0)--(7.4,0);
\draw[hp] (3.4,0) .. controls (4.4,1.0) and (6.4,1.0) .. (7.4,0);
\draw[hp] (2.6,0) .. controls (3.3,-0.9) and (4.6,-0.9) .. (5.3,0);
\node[endp] at (0,0) {}; \node[vtx] at (2.6,0) {}; \node[vtx] at (3.4,0) {}; \node[endp] at (4.6,0) {}; \node[vtx] at (5.3,0) {}; \node[vtx] at (7.4,0) {};
\node[lab] at (0,-0.3) {$u$}; \node[lab] at (2.5,-0.3) {$h$}; \node[lab] at (3.4,-0.3) {$s$}; \node[lab] at (5.45,-0.3) {$y$}; \node[lab] at (7.4,-0.3) {$t$}; \node[lab] at (4.95,0.25) {$e$};
\end{scope}
\end{tikzpicture}
\caption{The proof of Lemma \ref{lem:reduce}. Above, $Q=HK_0$ and the edge $st$ of $C$, which closes $K_0$ to the cycle $K$. Below, Case 2 with $x=h$. The path $Q'=HE'$ uses the edge $hy$ of $C$ and the edge $st$, and it does not use the junction $hs$ and the edge $e$ of $K$ at $y$.}\label{fig:reduce}
\end{figure}

\case{1} $H$ is empty. Then $Q$ is a closable path of the Hamiltonian cycle $K$, and $K$ has $k\ge 1$ edges outside $C$. Let $e$ be one of them, and let $Q'$ be the path $K-e$. Then $d(Q',C)=k-1$, and $\dist(Q,Q')\le 4$ by Lemma \ref{lem:samecycle}. End of Case 1.

Assume from now on that $H$ is not empty. Let $u=\first(H)$ and $h=\last(H)$. The junction $hs$ is the only edge of $Q$ between $V(H)$ and $V(K)$.

\case{2} An endpoint $x$ of $H$ is adjacent in $C$ to a vertex $y$ of $K$. One of the two edges of $C$ at $y$ is $xy$, so some edge $e$ of $K$ at $y$ is outside $C$. Let $E'$ be the path $K-e$, read so that $\first(E')=y$. If $x=h$, let $Q'=HE'$. If $x\ne h$, then $x=u$, and we let $Q'=H\rv E'$. In both cases $Q'$ is a Hamiltonian path of $G$ whose junction $xy$ is an edge of $C$. Its edges outside $C$ are those of $H$ and those of $K$ other than $e$. Each of them is an edge of $Q$. Thus $d(Q',C)\le k-1$. By Lemma \ref{lem:cyclic}(ii) and (i), $\dist(Q,Q')\le 8$. End of Case 2.

\case{3} No endpoint of $H$ is adjacent in $C$ to a vertex of $K$. Then $hs$ is outside $C$. First we describe $Q$.

The path $C-st$ is a Hamiltonian path of $G$ with the endpoints $s$ and $t$, which are vertices of $K$. Let $r\ge 1$ be the number of maximal runs of vertices of $H$ along $C-st$. Each run has a vertex of $K$ on either side, so $2r$ edges of $C-st$ join $V(H)$ to $V(K)$. None of them is an edge of $Q$. By the assumption of this case, both neighbours of $u$ in $C$ are vertices of $H$. So $H$ has at least three vertices, and $u\ne h$. The vertex $u$ is in only one edge of $Q$, so some edge of $C$ between two vertices of $H$ is not an edge of $Q$. The path $C-st$ has $n-1$ edges and $Q$ has $n-1-k$ edges of $C$, all of them edges of $C-st$. So exactly $k$ edges of $C-st$ are not edges of $Q$, and $2r+1\le k\le 4$. Thus $r=1$. So the vertices of $H$ are consecutive on $C$. Let $A$ be the path of $C$ on the vertex set $V(H)$. The vertices of $K$ are then also consecutive on $C$, so the cycle $K$ has an edge outside $C$. Both $u$ and $h$ are internal vertices of $A$, so $H$ has an edge outside $C$. Let
\[
a=|E(H)\setminus E(C)|=d(H,A),\qquad b=|E(K)\setminus E(C)|.
\]
Then $a\ge 1$, $b\ge 1$, and $k=a+b+1$, where the last term counts $hs$.

Next we show the following. Let $H'$ be a Hamiltonian path of $G[V(H)]$ and let $E'$ be a closable path of $K$ such that $H'E'$ is a Hamiltonian path of $G$. Let $u'=\first(H')$, $v'=\last(H')$ and $a'=|E(H')\setminus E(C)|$.
\begin{enumerate}[label=(\roman*),nosep]
\item If $H'$ is closable, or if $u'$ has no neighbour in $K$, then there is a Hamiltonian path $Z$ of $G$ with $d(Z,C)\le a'+b$ and $\dist(H'E',Z)\le 33$.
\item Assume that $b=1$ and $a'\le 2$. Let $H^*$ be the result of a backbite at $v'$ on $H'$ in $G[V(H)]$ that adds an edge of $C$, and assume that $H^*$ has at most one edge outside $C$. Then there is a Hamiltonian path $Q'$ of $G$ with $d(Q',C)\le 3$ and $\dist(H'E',Q')\le 33$.
\end{enumerate}

Proof of (i). First we find a closable Hamiltonian path $H''$ of $G[V(H)]$ with $\last(H'')=v'$, such that $\dist(H'E',H''E')\le 1$ and the cycle $L$ formed by $H''$ and its closing edge has at most $a'+2$ edges outside $C$. If $H'$ is closable, let $H''=H'$. Assume that $u'$ and $v'$ are not adjacent and that $u'$ has no neighbour in $K$. Then $\deg(u')+\deg(v')\ge n$. All neighbours of $u'$ are in $V(H)$, and $v'$ has at most $|V(K)|$ neighbours outside $V(H)$. So in the graph $G[V(H)]$ the degrees of $u'$ and $v'$ add up to at least $n-|V(K)|=|V(H)|$. By Lemma \ref{lem:closing} applied to the graph $G[V(H)]$, there is a backbite at $u'$ on $H'$ that results in a closable path $H''$. It does not move the other endpoint, so $\last(H'')=v'$, and the same backbite takes $H'E'$ to $H''E'$. A backbite adds one edge, so the cycle $L$ has two edges that $H'$ does not have.

The cycles $L$ and $K$ form a 2-factor of $G$ with at most $a'+2+b$ edges outside $C$. By Lemma \ref{lem:join} there is a Hamiltonian path $Z$ of $G$ that is a concatenation of closable paths of $L$ and $K$ with $d(Z,C)\le a'+b$. The path $H''E'$ is also a concatenation of closable paths of $L$ and $K$. By Lemma \ref{lem:cyclic}(iii), $\dist(H''E',Z)\le 32$. End of proof for (i).

Proof of (ii). If $u'$ has no neighbour in $K$, then (i) gives a path $Z$ with $d(Z,C)\le a'+b\le 3$, and we take $Q'=Z$. Assume that $u'$ has a neighbour $w$ in $K$. Let $E''$ be a closable path of $K$ with $\first(E'')=w$. Then $(H')\rv E''$ is a Hamiltonian path of $G$, and $\dist(H'E',(H')\rv E'')\le 3$ by Lemma \ref{lem:cyclic}(i). Its first vertex is $v'$. So the backbite at $v'$ takes it to $Q'=H^{**}E''$, where $H^{**}$ is $H^*$ written with $\last(H^{**})=u'$. See Figure \ref{fig:expose}. The path $Q'$ has at most one edge outside $C$ in $H^{**}$, at most $b=1$ in $E''$, and the junction $u'w$. So $d(Q',C)\le 3$, and $\dist(H'E',Q')\le 4$. End of proof for (ii).

\begin{figure}[ht]
\centering
\begin{tikzpicture}[x=1cm,y=1cm]
\node[lab,anchor=east] at (-0.4,0) {$H'E'$};
\seg{0}{3.0}{0}{$H'$} \draw[hp] (3.0,0)--(3.8,0); \seg{3.8}{7.4}{0}{$E'$}
\node[endp] at (0,0) {}; \node[vtx] at (3.0,0) {}; \node[vtx] at (3.8,0) {}; \node[endp] at (7.4,0) {};
\node[lab] at (0,-0.3) {$u'$}; \node[lab] at (3.0,-0.3) {$v'$};
\begin{scope}[yshift=-1.6cm]
\node[lab,anchor=east] at (-0.4,0) {$(H')\rv E''$};
\seg{0}{3.0}{0}{$(H')\rv$} \draw[hp] (3.0,0)--(3.8,0); \seg{3.8}{7.4}{0}{$E''$}
\node[endp] at (0,0) {}; \node[vtx] at (3.0,0) {}; \node[vtx] at (3.8,0) {}; \node[endp] at (7.4,0) {};
\node[lab] at (0,-0.3) {$v'$}; \node[lab] at (3.0,-0.3) {$u'$}; \node[lab] at (3.8,-0.3) {$w$};
\end{scope}
\begin{scope}[yshift=-3.6cm]
\node[lab,anchor=east] at (-0.4,0) {$Q'$};
\draw[hp] (0,0)--(1.1,0); \draw[removed] (1.1,0)--(1.8,0); \draw[hp] (1.8,0)--(3.0,0); \draw[hp] (3.0,0)--(3.8,0); \seg{3.8}{7.4}{0}{$E''$}
\draw[hp] (0,0) .. controls (0.5,0.8) and (1.3,0.8) .. (1.8,0);
\node[vtx] at (0,0) {}; \node[endp] at (1.1,0) {}; \node[vtx] at (1.8,0) {}; \node[vtx] at (3.0,0) {}; \node[vtx] at (3.8,0) {}; \node[endp] at (7.4,0) {};
\node[lab] at (0,-0.3) {$v'$}; \node[lab] at (3.0,-0.3) {$u'$}; \node[lab] at (3.8,-0.3) {$w$};
\end{scope}
\end{tikzpicture}
\caption{The proof of (ii) in Case 3 of Lemma \ref{lem:reduce}. At most three backbites reverse $H'$ and attach its former first vertex $u'$ to a neighbour $w$ in $K$. Then $v'$ is the first vertex, and the backbite at $v'$ that adds an edge of $C$ can be made.}\label{fig:expose}
\end{figure}
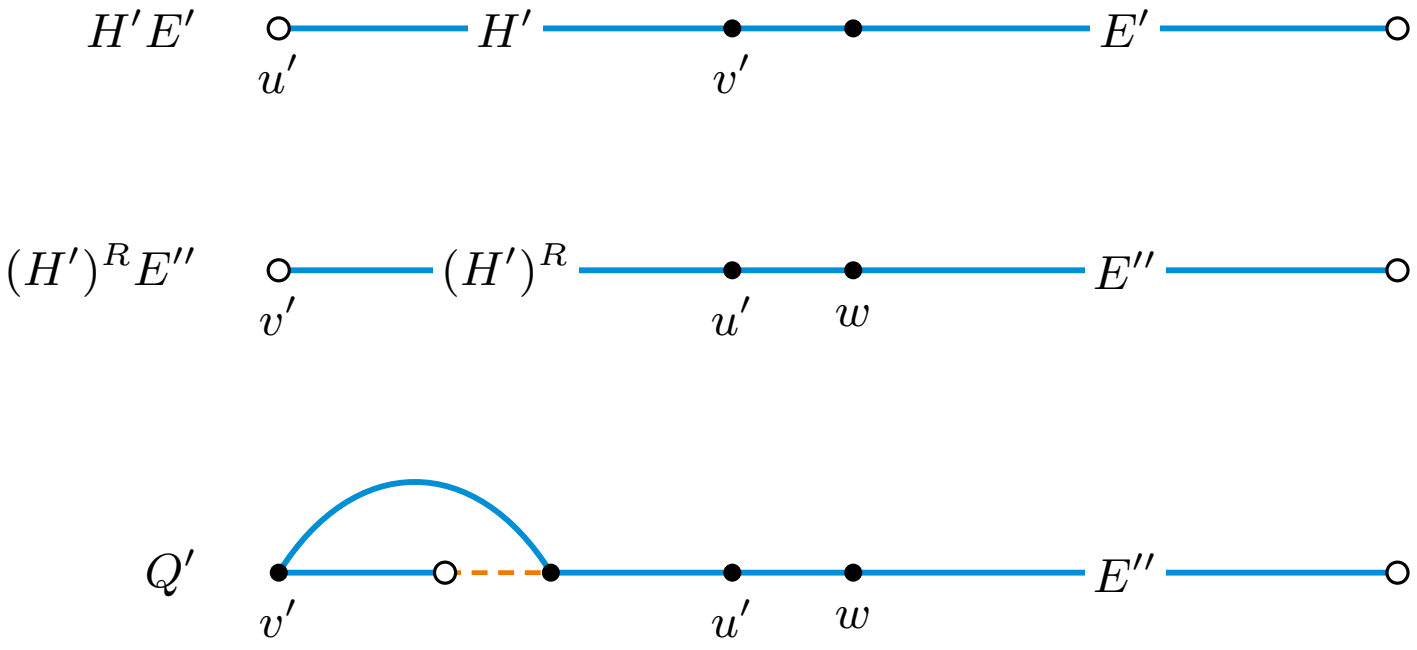

\case{3.1} $u\sim h$. Then $H$ is closable. By (i) with $H'=H$ and $E'=K_0$, there is a Hamiltonian path $Z$ of $G$ with $d(Z,C)\le a+b=k-1$ and $\dist(Q,Z)\le 33$. We take $Q'=Z$. End of Case 3.1.

\case{3.2} $u$ and $h$ are not adjacent. Each of $u$ and $h$ is in two edges of $A$ and in one edge of $H$, so each of them is in an edge of $A$ that is not an edge of $H$. Since $u$ and $h$ are not adjacent, these are two different edges. Thus $a=d(H,A)\ge 2$. Since $a+b+1=k\le 4$ and $b\ge 1$, we have $a=2$, $b=1$ and $k=4$. The paths $A$ and $H$ satisfy the assumptions of Lemma \ref{lem:pathrepair}. The graph $F$ of that lemma is a subgraph of $G[V(H)]$, and an edge of $A$ is an edge of $C$.

Assume that (i) of Lemma \ref{lem:pathrepair} holds, with a backbite on $H$ that results in $H_1$. If the backbite is at $u$, the same backbite takes $Q=HK_0$ to $Q'=H_1K_0$, and $d(Q',C)\le 1+1+b=3$. If the backbite is at $h$, then (ii) above with $H'=H$, $E'=K_0$ and $H^*=H_1$ gives a path $Q'$ with $d(Q',C)\le 3$ and $\dist(Q,Q')\le 33$.

Assume that (ii) of Lemma \ref{lem:pathrepair} holds. We use it for the endpoint $u$ of $H$. The first backbite is at $u$. It takes $Q=HK_0$ to $H_1K_0$, where $\last(H_1)=h$ and $H_1$ has at most two edges outside $C$. The second backbite is at $h$ on $H_1$, and its result $H_2$ has at most one edge outside $C$. By (ii) above with $H'=H_1$, $E'=K_0$ and $H^*=H_2$, there is a path $Q'$ with $d(Q',C)\le 3$ and $\dist(H_1K_0,Q')\le 33$. Then $\dist(Q,Q')\le 34$.

In each case $d(Q',C)\le 3<k$. End of Case 3.2.
\end{proof}

\begin{proof}[Proof of Lemma \ref{lem:excess}]
Let $Q_0=Q$. As long as $d(Q_i,C)\ge 1$, Lemma \ref{lem:reduce} gives a Hamiltonian path $Q_{i+1}$ of $G$ with $d(Q_{i+1},C)<d(Q_i,C)$ and $\dist(Q_i,Q_{i+1})\le 34$. Since $d(Q_0,C)\le 4$, there is an index $j\le 4$ with $d(Q_j,C)=0$. Every edge of $Q_j$ is an edge of $C$, so $Q_j$ is a closable path of $C$. By Lemma \ref{lem:samecycle}, $\dist(Q_j,P)\le 4$. Thus $\dist(P,Q)\le 4\cdot 34+4=140$.
\end{proof}

This concludes the proof of Theorem \ref{thm:main}. Table \ref{tab:costs} lists the number of backbites that each statement in the proof allows.

\begin{table}[ht]
\centering
\begin{tabular}{@{}llr@{}}
\toprule
Statement & From, to & Backbites\\
\midrule
Lemma \ref{lem:closing} & a Hamiltonian path, a closable one & $1$\\
Lemma \ref{lem:samecycle} & two closable paths of one Hamiltonian cycle & $4$\\
Lemma \ref{lem:cyclic}(i) & $HE$, $H\rv E'$ & $3$\\
Lemma \ref{lem:cyclic}(ii) & $HE$, $HE'$ & $8$\\
Lemma \ref{lem:cyclic}(iii) & two concatenations of closable paths of two cycles & $32$\\
Lemma \ref{lem:merger} & such a concatenation, a closable path of a merged cycle & $33$\\
Lemma \ref{lem:completion} & a path followed by a closable path, a closable Hamiltonian path & $34$\\
Lemma \ref{lem:reduce} & a path with $k\le 4$ edges outside $C$, one with fewer & $34$\\
Lemma \ref{lem:excess} & a path with at most four edges outside $C$, a closable path of $C$ & $140$\\
Proposition \ref{prop:stage} & a closable path of $C$, one of the next cycle & $174$\\
Theorem \ref{thm:main} & any two Hamiltonian paths & $174n+6$\\
\bottomrule
\end{tabular}
\caption{The number of backbites that each statement allows. We have not tried to make these numbers small.}\label{tab:costs}
\end{table}

\section{Switches of Hamiltonian cycles}\label{sec:switch}

In this section we prove Theorem \ref{thm:switch}. Part (i) uses only Proposition \ref{prop:select} and the lemmas of Section \ref{sec:factors}. Part (ii) uses the proof of Theorem \ref{thm:main}.

\begin{proof}[Proof of Theorem \ref{thm:switch}]
We may assume that $C\ne D$.

Proof of (i). We show that there is a Hamiltonian cycle $C'$ of $G$ with
\begin{equation}\label{eq:switchstep}
|E(C')\cap E(D)|>|E(C)\cap E(D)|\quad\text{and}\quad d(C,C')\le 10.
\end{equation}
Then $C'\ne C$, so $C'$ is obtained from $C$ by a switch of size at most $10$, and fewer edges of $D$ are missing from $C'$ than from $C$. Repeating this at most $m$ times, with $C'$ in the role of $C$, gives (i).

By Proposition \ref{prop:select} there are a pair $f$ of distinct vertices of $G$ and a 2-factor $T$ of $G+f$ such that (S1), (S2) and (S3) hold. First we find a 2-factor $T_0$ of $G$ with at most as many components as $T$ such that
\begin{equation}\label{eq:switchT0}
|E(T_0)\cap E(D)|>|E(C)\cap E(D)|\quad\text{and}\quad d(C,T_0)\le d(C,T)+1.
\end{equation}
If $f$ is an edge of $G$, let $T_0=T$. Then \eqref{eq:switchT0} holds by (S2). Assume that $f$ is not an edge of $G$, and write $f=az$. By (S1), $az$ is an edge of $T$. Since $G$ is an Ore graph, $\deg(a)+\deg(z)\ge n$. By Lemma \ref{lem:repair} there is an edge $pq$ of $T$ such that $T_0=(T-\{az,pq\})+\{aq,zp\}$ is a 2-factor of $G$ with at most as many components as $T$. The pair $az$ is not an edge of $D$ and not an edge of $C$. So $T_0$ has all the edges of $D$ that $T$ has, except possibly $pq$, and it has at most one more edge outside $C$ than $T$ has. By (S2), \eqref{eq:switchT0} holds.

Next we reduce the number of components. Let $T_1$ be a 2-factor of $G$ with more than one component. Since $D$ is a Hamiltonian cycle, it has an edge $c_1c_2$ such that $c_1$ and $c_2$ are in different components of $T_1$. We apply Lemma \ref{lem:reconnect} to $T_1$, which is a 2-factor of $G+f$, with this edge $c_1c_2$. Vertices $r_1$ and $r_2$ as in that lemma exist by the note that follows it. The lemma gives a 2-factor $T_1'$ of $G+f$. By (i) of that lemma, every edge of $T_1'$ is an edge of $G$, and $d(T_1,T_1')\le 3$. By (ii), $T_1'$ has at least as many edges of $D$ as $T_1$ has. By (iii), $T_1'$ has fewer components than $T_1$.

By (S3), $T_0$ has at most three components. So at most two applications of this step, starting from $T_0$, give a Hamiltonian cycle $C'$ of $G$ with $|E(C')\cap E(D)|\ge |E(T_0)\cap E(D)|$. By \eqref{eq:switchT0}, $C'$ has more edges of $D$ than $C$ has. If $T$ has at most two components, then $d(C,T)\le 4$ and the step is applied at most once, so $d(C,C')\le 4+1+3=8$. If $T$ has three components, then $d(C,T)=3$ by (S3), so $d(C,C')\le 3+1+3+3=10$. Thus \eqref{eq:switchstep} holds. End of proof for (i).

Proof of (ii). Let $C_0=C$ and let $Q_0$ be a closable path of $C_0$. As in the proof of Theorem \ref{thm:main}, Propositions \ref{prop:select} and \ref{prop:stage} give Hamiltonian cycles $C_0,C_1,\dots,C_r=D$ of $G$ and a closable path $Q_j$ of each $C_j$ such that $|E(C_{j+1})\cap E(D)|>|E(C_j)\cap E(D)|$ and $\dist(Q_j,Q_{j+1})\le 174$ for $0\le j\le r-1$. The number of edges of $D$ that are not edges of $C_j$ decreases with $j$, so $r\le m$. Thus $\dist(Q_0,Q_r)\le 174m$. So there are Hamiltonian paths $P_0,P_1,\dots,P_L$ of $G$ with $L\le 174m$ such that $P_0=Q_0$, $P_L=Q_r$, and $P_{i+1}$ is the result of a backbite on $P_i$ for $0\le i\le L-1$.

For each $i$ we define a Hamiltonian cycle $Z_i$ of $G$. If $P_i$ is closable, let $Z_i$ be the cycle formed by $P_i$ and its closing edge. Assume that $P_i$ is not closable. Then its endpoints are not adjacent, so their degrees add up to at least $n$. By Lemma \ref{lem:closing} a backbite on $P_i$ results in a closable path $P_i'$. Let $Z_i$ be the cycle formed by $P_i'$ and its closing edge. By Observation \ref{obs:backbite} a backbite removes one edge and adds one edge. So in both cases at most two edges of $Z_i$ are not edges of $P_i$, and at most one edge of $P_i$ is not an edge of $Z_i$. Since $P_0$ is a closable path of $C$ and $P_L$ is a closable path of $D$, we have $Z_0=C$ and $Z_L=D$.

Let $0\le i\le L-1$, and let $e$ be an edge of $Z_i$ that is not an edge of $Z_{i+1}$. Then $e$ is of one of three kinds. Either $e$ is not an edge of $P_i$, or $e$ is an edge of $P_i$ and not an edge of $P_{i+1}$, or $e$ is an edge of $P_{i+1}$ and not an edge of $Z_{i+1}$. At most two edges of $Z_i$ are of the first kind. At most one is of the second kind, because $P_{i+1}$ is the result of a backbite on $P_i$. At most one is of the third kind. So at most four edges of $Z_i$ are not edges of $Z_{i+1}$. Thus $Z_{i+1}=Z_i$, or $Z_{i+1}$ is obtained from $Z_i$ by a switch of size at most $4$. We remove from the sequence $Z_0,\dots,Z_L$ every cycle that is equal to the one before it. The sequence that remains is as required in (ii). End of proof for (ii).
\end{proof}

The passage from Hamiltonian paths to Hamiltonian cycles in the proof of (ii) is due to \c{C}am \cite{C}.

\section*{Acknowledgements}

The proofs in this paper were found with the help of the AI systems GPT-6.2 Astra of OpenAI and Claude Fable 5.2 of Anthropic. The author is responsible for the content of the paper. This research was supported by an NSERC Discovery Grant to Neal Madras (RGPIN-2025-06291).

\end{document}